\documentclass[12pt]{amsart}
\usepackage{amsmath,amssymb,amsthm,amsfonts}
\usepackage{url}
\usepackage[margin=1in]{geometry}
\usepackage{cleveref}

\usepackage{setspace}
\theoremstyle{plain}
\newtheorem{theorem}{Theorem}[section]
\newtheorem{proposition}[theorem]{Proposition}
\newtheorem{lemma}[theorem]{Lemma}
\newtheorem{corollary}[theorem]{Corollary}
\theoremstyle{remark}
\newtheorem{remark}[theorem]{Remark}
\newtheorem{definition}[theorem]{Definition}

\newcommand{\Hn}{\mathbb{H}^n}
\newcommand{\Cn}{\mathbb{C}^n}
\newcommand{\R}{\mathbb{R}}
\newcommand{\N}{\mathbb{N}}
\newcommand{\Rstar}{\mathbb{R}^*}
\newcommand{\FS}{\mathcal{F}_S}

\begin{document}

\title[A Bridging Identity for the Strichartz Fourier Transform]{A Bridging Identity Between the Group Fourier Transform and the Strichartz Fourier Transform\\ on the Heisenberg Group}
\author{R. Lakshmi Lavanya}
\address{Department of Mathematics, Indian Institute of Science Education and Research (IISER) Tirupati, Yerpedu, Tirupati 517619, Andhra Pradesh, India.}
\email{rlakshmilavanya@labs.iisertirupati.ac.in}
\date{}

\begin{abstract}
We record a pointwise identity relating the classical Weyl transform and the Strichartz Weyl transform, and show that it specialises to an analogous identity relating the classical, operator-valued group Fourier transform on the Heisenberg group to the Strichartz Fourier transform. This sharpens the previously known relation between these two transforms, which held only at the level of squared norms. We discuss the limited scope of the Weyl-level identity relative to its Fourier-level specialisation. This bridging identity transports results in both directions. From the group Fourier transform side, it yields simplified, unified proofs of existing Strichartz Fourier transform results, including Hardy's and Ingham's theorems. It also yields a kernel-free proof that Strichartz Fourier multiplier operators coincide with classical joint spectral multipliers, recovering the $L^p$-boundedness and translation-invariance results of Dasgupta and Gulia without the explicit convolution-kernel computation. The same mechanism yields a positivity transfer and a weighted Plancherel identity linking the Strichartz Fourier transform to Sobolev norms. Conversely, from the Strichartz Fourier transform side, the same identity transports a family of weighted norm inequalities for the Strichartz Fourier transform, including Pitt's inequality, a Heisenberg-Pauli-Weyl uncertainty principle, and Paley's inequality, into corresponding statements for the group Fourier transform, previously unavailable outside the case $p=q=2$. In the opposite direction, we carry both the classical and the recent sharp Bochner-Riesz boundedness thresholds for the sublaplacian to the SFT-side, where  this result was previously obtained via the Strichartz Weyl transform. We show that interpolation, the natural argument available on the Strichartz Fourier transform side alone, cannot reproduce the sharp threshold. We do not reprove the existing theorems on either side. Our contribution is the bridging identity itself, and the two-directional transport of results between the group Fourier transform and the Strichartz Fourier transform.
\end{abstract}

\subjclass[2020]{Primary 43A85, 42C05; Secondary 33C45, 35P10}

\keywords{Heisenberg group, group Fourier transform, Strichartz Fourier transform, Weyl transform, special Hermite expansions, spectral theory, Gelfand transform, Hecke-Bochner formula, Bochner-Riesz means, uncertainty principle}

\maketitle

\section{Introduction}
\label{sec:intro}

The group Fourier transform on the Heisenberg group has been studied for
several decades, and many results on $\Hn$ have been obtained by analogy
with their Euclidean counterparts. Hardy's and Ingham's uncertainty
theorems, Pitt's inequality, and Paley's inequality all began as
statements about the classical Fourier transform on $\R^n$ before being
transferred to $\Hn$. The transfer from one setting to the other is often
far from routine. The group Fourier transform $\hat f(\lambda)$ on $\Hn$
is obtained by integrating $f$ against the Schr\"odinger representation
$\pi_\lambda$, and it is operator-valued. For each $\lambda$, $\hat
f(\lambda)$ is a bounded operator on $L^2(\R^n)$, in contrast to the
scalar-valued Euclidean Fourier transform. As a result, many techniques
that are immediate on $\R^n$ become unavailable or substantially harder to
execute once the transform takes values in operators rather than scalars.
Consequently, each Heisenberg analogue has typically needed a separate,
more involved proof of its own.

More recently, Thangavelu introduced a scalar-valued alternative, the
Strichartz Fourier transform $\FS(f)$ \cite{Thangavelu2023}. It is defined
on the Heisenberg fan $\Omega\times\Cn$ via twisted convolution against
Laguerre functions. Because $\FS$ is scalar-valued, it raises the prospect
of proving Heisenberg analogues of Euclidean results by arguments much
closer in spirit to the Euclidean originals, circumventing the
operator-valued difficulties of $\hat f$. 
The definition of the Strichartz Fourier transform and the theory built
around it suggest that working with it often calls for its own
analysis of Laguerre or Bessel asymptotics. Although the Heisenberg group
itself is by now a familiar setting, the Strichartz Fourier transform's own
framework can make this feel like a new subject altogether. Given the
rich literature already built around the group Fourier transform, one
might look for a way to make use of this to obtain results for $\FS$. 
We refer to the group Fourier transform as GFT and the Strichartz Fourier transform as SFT, especially if both occur in a single sentence.

A \emph{norm}-level relation between the group Fourier transform and the Strichartz Fourier transform was obtained in \cite{Thangavelu2023}, where it was used to restate
the classical Hardy and Ingham theorems for the group Fourier transform
directly in terms of $\FS$. For $a = (\lambda,(2k+n)|\lambda|) \in R_k$,
\begin{equation}\label{eq:normshadow}
\int_{\mathbb{C}^n} |\mathcal{F}_S(f)(a,z)|^2\,dz
= (2\pi)^n |\lambda|^{-n} \|\hat f(-\lambda) P_k(-\lambda)\|_{HS}^2.
\end{equation}
It is used again by Dasgupta, Gulia, Pusti, and
Thangavelu \cite{DGPT2026} to transport
Hardy-type and Pitt-type inequalities for the conformal sublaplacian, known
at the operator-valued level, to the case $p=q=2$ of the SFT-side Pitt's inequality. In both instances, the norm identity
lets a known GFT result be restated for SFT without reproving it from scratch. This is enough to transfer
\emph{norm-level} hypotheses, such as Hilbert-Schmidt decay, from one
transform to the other. 

It is natural to ask whether a pointwise operator relation underlies this
norm identity, one that would hold before any norm is taken. In other
words, can $\FS(f)(a,\cdot)$ be
recovered from $\hat f(-\lambda)P_k(-\lambda)$? This question leads to a companion question that arises one level down. The Strichartz Weyl
transform $W_{S,\lambda}$, recently introduced in \cite{LSWT}, is
the operator through which $\FS$ itself factors on each ray. Does an
analogous identity hold directly between it and the classical Weyl
transform $W_\lambda$?~\Cref{sec:weylbridge} records that such
an identity does hold, and we refer to it as the \textit{Weyl bridge}. Its proof relies on the definition of $W_{S,\lambda,k}$ and only those properties which are obtained from the classical facts in \Cref{sec:prelim}. This means the current work is independent of the further theory of $W_{S,\lambda,k}$ developed in \cite{LSWT}. We observe that an equivalent form of the Weyl bridge already appears,
in a masked form, in the proof of \cite[Thm.~4.7(ii)]{LSWT}. From the Weyl bridge we obtain in \Cref{sec:bridging} the bridging identity between the GFT and the SFT, and refer to it as the \textit{Fourier bridge}. We also discuss why the
Weyl bridge is not as widely applicable as the Fourier bridge. This Fourier bridge carries information, such as sign,
phase, and fine regularity of $\FS(f)(a,\cdot)$, that is invisible once the identity has been passed through a norm.

The paper is organised as follows. \Cref{sec:weylbridge} records a bridging
identity at the level of the classical and Strichartz Weyl transforms.
\Cref{sec:bridging} specialises this to the bridging identity between the
group Fourier transform and the Strichartz Fourier transform
(\Cref{thm:main} and \Cref{cor:pointwise}).
\Crefrange{sec:spectralidentity}{sec:sobolev} use this identity to
transport results from the GFT to the SFT. These are a reconstruction and Plancherel consistency statement
(\Cref{sec:reconstruction}), a closed-form heat kernel computation
(\Cref{sec:heatkernel}), Hardy's and Ingham's theorems
(\Cref{sec:classicaltheorems}), a kernel-free identification of
SFT-side multipliers with classical joint spectral multipliers
(\Cref{sec:multiplier-transfer}), and a positivity and weighted Plancherel
transfer (\Cref{sec:further,sec:sobolev}). \Cref{sec:transport} runs the
identity in the opposite direction. It transports weighted norm
inequalities of Pitt, Heisenberg-Pauli-Weyl, and Paley type from the
SFT to the GFT. \Cref{sec:bochnerriesz} transports the classical and recent sharp
Bochner-Riesz thresholds for the sublaplacian to the SFT. It also
discusses the limits of reaching the sharp threshold by methods native to
the SFT.

 The bridging identity of \Cref{thm:main}
supplies a single formal mechanism. Results for the Strichartz Fourier
transform can be read off from, or transported to, the group Fourier
transform, and vice versa. Sections~\ref{sec:reconstruction}-\ref{sec:classicaltheorems}
and~\Cref{sec:bochnerriesz} recover known results as formal consequences
of this mechanism, rather than by direct computation on either side. The
substantive new results of the paper are concentrated in
\Cref{sec:transport}, where known inequalities are transported to the
group Fourier transform for the first time. The value of the bridge, we
suggest, lies less in any single theorem recovered through it than in
the breadth of what becomes accessible, on both sides, once the two
transforms are seen to be linked by this one identity.

Throughout, we do not reprove any of the classical, operator-valued
results cited as external input, nor the Strichartz Fourier transform
restatements already available in
\cite{Thangavelu2023,DG2026,DGPT2026}. Our contribution has three
parts. The first is the bridging identity itself. The second is the
new results it yields for the Strichartz Fourier transform, each
proved by combining the bridging identity with the corresponding
GFT result rather than from scratch. The third
is that of obtaining new results on the GFT-side from existing ones on the SFT-side. Combined together, these give a systematic transport in both directions, between
hypotheses expressed on the GFT-side and the SFT-side.

\section{Definitions and Preliminaries}
\label{sec:prelim}

\subsection{The group Fourier transform on the Heisenberg group}

Let $\Hn$ denote the $(2n+1)$-dimensional Heisenberg group, whose underlying manifold is $\Cn\times\R$, with group law
$$
(z,t)(w,s) := \Big(z+w,\ t+s+\tfrac12\operatorname{Im}(z\cdot\bar w)\Big), \qquad (z,t),(w,s)\in\Hn.
$$
This is a step two nilpotent Lie group, and Lebesgue measure $dz\,dt$ on $\Cn\times\R$ is the Haar measure on $\Hn$.

Write $z=x+iy\in\Cn$. The Schr\"odinger representation of $\Hn$ is
$$
\pi_\lambda(z,t)\varphi(\xi) = e^{i\lambda t}e^{i\lambda(x\cdot\xi+\frac12 x\cdot y)}\varphi(\xi+y), \qquad \varphi\in L^2(\R^n),\ \xi\in\R^n,\ \lambda\in\Rstar.
$$
The \emph{group Fourier transform} of $f\in L^1(\Hn)$ is
$$
\hat f(\lambda) = \int_{\Hn} f(z,t)\,\pi_\lambda(z,t)\,dz\,dt,
$$
a bounded operator on $L^2(\R^n)$ for each $\lambda$.\\

For $g\in L^1(\Cn)$, its \emph{Weyl transform} is defined as
$$
W_\lambda(g) := \int_{\Cn} g(z)\,\pi_\lambda(z,0)\,dz.
$$
Writing $f^\lambda(z):=\int_\R e^{i\lambda t}f(z,t)\,dt$ for the inverse Fourier transform of $f$ in the central variable, a direct computation gives the standard identity
\begin{equation}
\hat f(\lambda) = W_\lambda\big(f^\lambda\big).
\label{eq:ftweyl}
\end{equation}
For $\mu\in\Rstar$ the $\mu$-twisted convolution on $\Cn$ is
\begin{equation*}
g*_\mu h(z) := \int_{\Cn} g(z-w)h(w)\,e^{\frac{i\mu}{2}\operatorname{Im}(z\cdot\bar w)}\,dw.
\end{equation*}
The Weyl transform converts the twisted convolution product into composition of operators,
\begin{equation}
W_\mu(g*_\mu h) = W_\mu(g)\,W_\mu(h).
\label{eq:mult}
\end{equation}

The Weyl transform also satisfies the Plancherel formula
\begin{equation}
\|W_\mu(g)\|_{HS}^2\,|\mu|^n = (2\pi)^n\,\|g\|_2^2, \qquad g\in L^2(\Cn),
\label{eq:weylplancherel}
\end{equation}
and 
\begin{equation}
\|W_\mu(g)\|_{op} \leq \|g\|_{L^1(\Cn)}, \qquad g\in L^1(\Cn).
\label{eq:weyll1}
\end{equation}

Since the twisted-convolution phase factor is unimodular, Young's inequality gives
\begin{equation}
\|g*_\mu h\|_{L^1(\Cn)} \leq \|g\|_{L^1(\Cn)}\,\|h\|_{L^1(\Cn)}, \qquad g,h\in L^1(\Cn).
\label{eq:young}
\end{equation}

For every $\mu\in\Rstar$ and $g\in\mathcal S(\Cn)$, the Weyl transform admits the inversion formula
\begin{equation}
g(z) = (2\pi)^{-n}|\mu|^n\,\overline{tr\big(\pi_\mu(z,0)^*W_\mu(g)\big)}.
\label{eq:weylinverse}
\end{equation}

For $f,g\in L^1(\Hn)$, the convolution product on $\Hn$ is defined by
$$
f*g(z,t) := \int_{\Hn} f(w,s)\,g\big((w,s)^{-1}(z,t)\big)\,dw\,ds,
$$
where $(w,s)^{-1}=(-w,-s)$ by the group law of $\Hn$.

Consider  the involution $g^*(z,t) := \overline{g(-z,-t)}$, for a function $g$ defined on the Heisenberg group.
For $g,h\in L^1(\Hn)$, we have $g*h\in L^1(\Hn)$, and
\begin{equation}
\widehat{g*h}(\mu) = \widehat g(\mu)\,\widehat h(\mu), \qquad
\widehat{g^*}(\mu) = \widehat g(\mu)^*, \qquad \mu\in\Rstar.
\label{eq:groupconv}
\end{equation}

We will also need the standard covariance property of the group Fourier
transform under left translation. For $(u,s)\in\Hn$, let $\tau_{(u,s)}g(z,t)
:= g\big((u,s)^{-1}(z,t)\big)$ denote left translation. Then, for
$g\in L^1(\Hn)$,
\begin{equation}
\widehat{\tau_{(u,s)}g}(\mu) = \pi_\mu(u,s)\,\widehat g(\mu), \qquad \mu\in\Rstar.
\label{eq:translationcovariance}
\end{equation}

\subsection{Hermite functions and the Strichartz Fourier transform}
\label{subsec:hermite-sft}

For $\lambda\in\Rstar$, let $H(\lambda):=-\Delta+\lambda^2|x|^2$ on $\R^n$ denote the (scaled) \emph{Hermite operator}, with eigenvalues $(2k+n)|\lambda|$, $k\in\N$, each of multiplicity $d_k^n:=\binom{k+n-1}{n-1}$, 
and let $\{\Phi^\lambda_\alpha\}_{\alpha\in\N^n}$ be the corresponding orthonormal basis of scaled Hermite functions. Let $P_k(\lambda)$ denote the orthogonal projection of $L^2(\R^n)$ onto the span of $\{\Phi^\lambda_\alpha : |\alpha|=k\}$, the $k$-th eigenspace.

The \emph{Laguerre function} of type $n-1$ is
$$
\varphi^{n-1}_{k,\lambda}(z) := L_k^{n-1}\Big(\tfrac12|\lambda||z|^2\Big)e^{-\frac14|\lambda||z|^2}, \qquad z\in\Cn.
$$
These depend on $\lambda$ only through $|\lambda|$, and satisfy $\varphi^{n-1}_{k,\lambda}(0)=L_k^{n-1}(0)$.
For each fixed $k$ and $\lambda\neq0$, $\varphi^{n-1}_{k,\lambda}$ is a fixed-degree polynomial in $|z|^2$ multiplied by a Gaussian, hence lies in $L^1(\Cn)\cap L^\infty(\Cn)$. By \cite[eq.~(2.11)]{Thangavelu2023}, it satisfies
\begin{equation}
\sup_{z\in\Cn}\big|\varphi^{n-1}_{k,\lambda}(z)\big| = \varphi^{n-1}_{k,\lambda}(0).
\label{eq:laguerresup}
\end{equation}
The joint eigenfunctions of the sublaplacian $\mathcal L$ and the central derivative $T=\partial/\partial t$ on $\Hn$ are $e^{n-1}_{k,\lambda}(z,t) := e^{i\lambda t}\varphi^{n-1}_{k,\lambda}(z)$. 

Let $\Omega$ denote the \emph{Heisenberg fan}, defined as the union of the rays 
\begin{equation*}
R_k := \{(\lambda,\tau)\in\Rstar\times\R : \tau=(2k+n)|\lambda|\}, \qquad k=0,1,2,\dots,
\end{equation*}
together with the limiting ray $R_\infty := \{(0,\tau) : \tau\geq0\}$.

\begin{definition}[Strichartz Fourier transform, \cite{Thangavelu2023}]
\label{def:sftdefn}
For $f\in L^1\cap L^2(\Hn)$, the \emph{Strichartz Fourier transform} is defined by
\begin{equation}
\FS(f)(a,z) := f^{-\lambda}*_{-\lambda}\varphi^{n-1}_{k,\lambda}(z), \qquad a=(\lambda,(2k+n)|\lambda|)\in R_k,\ z\in\Cn.
\label{eq:sftdef}
\end{equation}
For $a=(0,\tau)$ on the limiting ray $R_\infty$, it is defined  by
\begin{equation}
\FS(f)(0,\tau,z) := (n-1)!\,2^{n-1}\int_{\Cn} f^0(z-w)\,\frac{J_{n-1}(\sqrt{\tau}|w|)}{(\sqrt{\tau}|w|)^{n-1}}\,dw,
\label{eq:sftdefinf}
\end{equation}
where $J_{n-1}$ is the Bessel function of order $n-1$.
\end{definition}

For this transform, many results including the Riemann-Lebesgue lemma, an inversion formula, a characterisation of the $L^2$-image via a reproducing-kernel condition, a Plancherel theorem, a Hausdorff-Young inequality, a Hecke-Bochner formula, and a characterisation of the image of the Schwartz space, the latter two via the Heisenberg motion group $\Hn\rtimes U(n)$ were all proved in \cite{Thangavelu2023}.

The Heisenberg fan $\Omega$ carries the measure given by
\begin{equation}
\int_\Omega \phi(a)\,d\nu(a) := (2\pi)^{-2n-1}\int_{-\infty}^\infty\sum_{k=0}^\infty \phi\big(\lambda,(2k+n)|\lambda|\big)\,|\lambda|^{2n}\,d\lambda,
\label{eq:fanmeasure}
\end{equation}
with which the Plancherel formula for $\FS$ \cite[Thm.~1.2]{Thangavelu2023} is 
\begin{equation*}
\int_{\Hn}|f(z,t)|^2\,dz\,dt = \int_\Omega\int_{\Cn}|\FS(f)(a,z)|^2\,dz\,d\nu(a).
\end{equation*}
In particular, for every $a=(\lambda,(2k+n)|\lambda|)\in R_k$,
\begin{equation}
(2\pi)^{-n}|\lambda|^n\,\varphi^{n-1}_{k,\lambda}*_{\lambda}\FS(f)(a,\cdot)(z) = \FS(f)(a,z), \qquad z\in\Cn,
\label{eq:reproducing}
\end{equation}
the reproducing identity for $\FS$ \cite[eq.~(2.12)]{Thangavelu2023}.

Let $\Phi^\lambda_{\alpha,\beta}(z):=\big(\pi_\lambda(z,0)\Phi^\lambda_\alpha,\Phi^\lambda_\beta\big)$ denote the matrix coefficients of $\pi_\lambda$. It is classical \cite{Thangavelu1993} that
\begin{equation}
\varphi^{n-1}_{k,\lambda}(z) = \sum_{|\alpha|=k}\Phi^\lambda_{\alpha,\alpha}(z).
\label{eq:laguerresum}
\end{equation}
We use the following standard facts repeatedly.

\begin{lemma}
\label{lem:matrixcoeff}
For $\alpha,\beta\in\N^n$ and $\lambda\in\Rstar$,
$$
W_\lambda\big(\Phi^\lambda_{\alpha,\beta}\big) = (2\pi)^n|\lambda|^{-n}\,Q_{\beta,\alpha},
$$
where $Q_{\beta,\alpha}$ is the rank-one operator $Q_{\beta,\alpha}\varphi := (\varphi,\Phi^\lambda_\alpha)\,\Phi^\lambda_\beta$.
\end{lemma}

\begin{corollary}
\label{cor:weyloflaguerre}
For every $k\in\N$ and $\lambda\in\Rstar$,
$$
W_\lambda\big(\varphi^{n-1}_{k,\lambda}\big) = (2\pi)^n|\lambda|^{-n}\,P_k(\lambda).
$$
\end{corollary}

For further details, we refer the reader to \cite{Thangavelu1993,Folland1989}.

\section{A Bridge at the Level of the Weyl Transforms}
\label{sec:weylbridge}

Recently, a scalar-valued Weyl transform, called the \emph{Strichartz Weyl transform}, was introduced in \cite{LSWT} as
\begin{align*}
W_{S,\lambda,k}(g) := g*_{-\lambda}\varphi^{n-1}_{k,\lambda}, \qquad g\in L^1\cap L^2(\Cn),
\end{align*}
the operator through which $\FS$ itself factors ray by ray,
\begin{align}
\FS(f)(a,\cdot) = W_{S,\lambda,k}(f^{-\lambda}), \qquad a=(\lambda,(2k+n)|\lambda|),
\end{align}
\label{eq:sftweyl}
\cite[Remark~3.3]{LSWT}. 

In the notation of \cite{LSWT}, let $B_\lambda$ denote the Bargmann transform,
write $\widetilde W_{-\lambda} := B_\lambda W_{-\lambda}B_\lambda^{-1}$, let
$Q_k^{(\lambda)}$ denote the orthogonal projection of $L^2(\R^n)$ onto
$\mathrm{span}\{\Phi^\lambda_\alpha : |\alpha|=k\}$, and let
$\Pi_k := B_\lambda Q_k^{(\lambda)}B_\lambda^{-1}$.

\begin{theorem}[{\cite[Thm.~4.7(ii)]{LSWT}}]
\label{thm:weylbridge-fock}
For $g\in L^1\cap L^2(\Cn)$,
\begin{align*}
\widetilde W_{-\lambda}\big(W_{S,\lambda,k}(g)\big) = (2\pi)^n|\lambda|^{-n}\,
\widetilde W_{-\lambda}(g)\circ\Pi_k.
\end{align*}
\end{theorem}

In an intermediate step of the proof of the above result, an identity relating the classical Weyl transform and the Strichartz Weyl transform appears. More precisely, it is hidden in an unconjugated form, prior to the passage to the Fock-space
picture via the Bargmann transform. 

For the sake of completeness, we record it as a result in its own
right, along with the proof. 

\begin{theorem}[Weyl-level bridge]
\label{thm:weylbridge}
For $g\in L^1\cap L^2(\Cn)$, $\lambda\in\Rstar$, and $k\in\N$,
\begin{align*}
W_{-\lambda}\big(W_{S,\lambda,k}(g)\big) = (2\pi)^n|\lambda|^{-n}\,W_{-\lambda}(g)\,P_k(-\lambda).
\end{align*}
\end{theorem}

\begin{proof}
Applying \eqref{eq:mult} at parameter $-\lambda$,
\begin{align*}
W_{-\lambda}\big(W_{S,\lambda,k}(g)\big) &= W_{-\lambda}\big(g*_{-\lambda}\varphi^{n-1}_{k,\lambda}\big) \\
&= W_{-\lambda}(g)\,W_{-\lambda}\big(\varphi^{n-1}_{k,\lambda}\big) \\
&= W_{-\lambda}(g)\cdot(2\pi)^n|\lambda|^{-n}P_k(-\lambda) \\
&= (2\pi)^n|\lambda|^{-n}\,W_{-\lambda}(g)\,P_k(-\lambda),
\end{align*}
by Corollary~\ref{cor:weyloflaguerre} at parameter $-\lambda$.
\end{proof}

Since $\Phi^\lambda_\alpha$ depends on $\lambda$ only through $|\lambda|$
(Section~\ref{subsec:hermite-sft}), $Q_k^{(\lambda)}=P_k(\lambda)=P_k(-\lambda)$,
so Theorem~\ref{thm:weylbridge-fock} is an equivalent, Fock-space form of
Theorem~\ref{thm:weylbridge}.

\section{A Bridge at the Level of the Fourier Transforms}
\label{sec:bridging}

\Cref{sec:weylbridge} gave a bridge at the level of Weyl transforms. We
now restrict it to the group Fourier transform and the Strichartz
Fourier transform. The next theorem records this specialisation. Most of
the results in the present paper rely on it.

\begin{theorem}
\label{thm:main}
For $f\in L^1\cap L^2(\Hn)$ and $a=(\lambda,(2k+n)|\lambda|)\in\Omega$,
\begin{align}
W_{-\lambda}\big(\FS(f)(a,\cdot)\big) = (2\pi)^n|\lambda|^{-n}\,\widehat f(-\lambda)\,P_k(-\lambda).
\label{eq:splitproduct}
\end{align}
\end{theorem}

\begin{proof}
Taking $g=f^{-\lambda}$ in Theorem~\ref{thm:weylbridge} and using the
identity $W_{-\lambda}(f^{-\lambda})=\hat f(-\lambda)$ (see \eqref{eq:ftweyl}) gives the desired bridging identity at the level of the Fourier transforms. 
\end{proof}

\begin{corollary}[Pointwise bridging identity]
\label{cor:pointwise}
For $f\in L^1\cap L^2(\Hn)$, for a.e. $a=(\lambda,(2k+n)|\lambda|)\in\Omega$ and a.e. $z\in\Cn$,
\begin{align}
\FS(f)(a,z) = \overline{\mathrm{tr}\Big(\pi_{-\lambda}(z,0)^*\,\widehat f(-\lambda)\,P_k(-\lambda)\Big)}.
\label{eq:pointwise-bridge}
\end{align}
\end{corollary}

\begin{proof}
Write $g:=\FS(f)(a,\cdot)$ and $T:=W_{-\lambda}(g)$. Since $f\in L^2(\Hn)$, $f^{-\lambda}\in L^2(\Cn)$ for a.e. $\lambda$. Since also $\varphi^{n-1}_{k,\lambda}\in L^1(\Cn)$, Young's inequality gives $g=f^{-\lambda}*_{-\lambda}\varphi^{n-1}_{k,\lambda}\in L^2(\Cn)$ for a.e. $a$. By Theorem~\ref{thm:main}, $T=(2\pi)^n|\lambda|^{-n}\hat f(-\lambda)P_k(-\lambda)$. Since $f\in L^1(\Hn)$, $\hat f(-\lambda)$ is bounded. Since $P_k(-\lambda)$ has finite rank, $T$ is finite rank. So $T$ is trace class.

Let $g_N$ be the partial sum of $g$'s expansion in the basis $\{\Phi^{-\lambda}_{\alpha,\beta}\}$ over $|\alpha|,|\beta|\leq N$. Set $S_N:=W_{-\lambda}(g_N)$. Each $g_N$ is a finite linear combination of special Hermite functions, so it is Schwartz. So \eqref{eq:weylinverse} applies to it directly,
$$
g_N(z) = (2\pi)^{-n}|\lambda|^n\,\overline{\mathrm{tr}\big(\pi_{-\lambda}(z,0)^*S_N\big)}, \qquad z\in\Cn.
$$
By Lemma~\ref{lem:matrixcoeff}, $S_N=P_NTP_N$, where $P_N$ is the orthogonal projection of $L^2(\R^n)$ onto $\mathrm{span}\{\Phi_\alpha : |\alpha|\leq N\}$. Since $T$ is trace class and $P_N\to I$ strongly, $S_N\to T$ in trace norm. Using unitarity of $\pi_{-\lambda}(z,0)$,
$$
\big|\mathrm{tr}\big(\pi_{-\lambda}(z,0)^*(T-S_N)\big)\big| \leq \|T-S_N\|_1,
$$
and the right side goes to $0$ uniformly in $z$. So $g_N(z)\to(2\pi)^{-n}|\lambda|^n\overline{\mathrm{tr}(\pi_{-\lambda}(z,0)^*T)}$ for every $z\in\Cn$. On the other hand $g_N\to g$ in $L^2(\Cn)$. So a subsequence of $(g_N)$ converges to $g$ a.e. Comparing the two limits gives
$$
g(z) = (2\pi)^{-n}|\lambda|^n\,\overline{\mathrm{tr}\big(\pi_{-\lambda}(z,0)^*T\big)}, \qquad \text{a.e. } z\in\Cn.
$$
Substituting $T=(2\pi)^n|\lambda|^{-n}\hat f(-\lambda)P_k(-\lambda)$ and simplifying the constants gives the claim.
\end{proof}

\begin{corollary}[Pointwise Weyl-level bridge]
\label{cor:weylbridgepointwise}
For $g\in L^1\cap L^2(\Cn)$, $\lambda\in\Rstar$, $k\in\N$, and a.e.\ $z\in\Cn$,
\begin{align*}
W_{S,\lambda,k}(g)(z) = \overline{\mathrm{tr}\Big(\pi_{-\lambda}(z,0)^*\,W_{-\lambda}(g)\,P_k(-\lambda)\Big)}.
\end{align*}
\end{corollary}

\begin{proof}
Identical to the proof of Corollary~\ref{cor:pointwise}, with $g$ in place of
$f^{-\lambda}$ and Theorem~\ref{thm:weylbridge} in place of Theorem~\ref{thm:main}.
\end{proof}

\begin{remark}[Radial functions]
\label{rem:radial}
Recall that $f$ is \emph{radial} if $f(z,t)$ depends only on $|z|$ and $t$,
equivalently if $f(uz,t)=f(z,t)$ for every $u\in U(n)$.
Let $\rho$ denote the metaplectic representation of $U(n)$ on $L^2(\R^n)$.
The Schr\"odinger representation satisfies
\begin{align*}
\pi_\lambda(uz,t) = \rho(u)^{-1}\pi_\lambda(z,t)\rho(u), \qquad u\in U(n).
\end{align*}
If $f$ is radial, this gives, for every $u\in U(n)$ and $\mu\in\Rstar$,
\begin{align*}
\hat f(\mu) = \rho(u)^{-1}\hat f(\mu)\rho(u),
\end{align*}
so $\hat f(\mu)$ commutes with $\rho(u)$. Since $\rho(u)$ acts irreducibly on
each eigenspace $\mathrm{ran}\,P_k(\mu)$, Schur's lemma gives
\begin{align*}
\hat f(\mu)P_k(\mu) = m_f\big(\mu,(2k+n)|\mu|\big)\,P_k(\mu)
\end{align*}
for a scalar $m_f(\mu,(2k+n)|\mu|)$.

Note that $\hat f(-\lambda)P_k(-\lambda)=m_f(a^-)P_k(-\lambda)$, with
$a^-:=(-\lambda,(2k+n)|\lambda|)$. Combined with Corollary~\ref{cor:pointwise}, this gives
\begin{align}
\FS(f)(a,z) &= \overline{\mathrm{tr}\big(\pi_{-\lambda}(z,0)^*\hat f(-\lambda)P_k(-\lambda)\big)} \notag \\
&= \overline{m_f(a^-)}\;\overline{\mathrm{tr}\big(\pi_{-\lambda}(z,0)^*P_k(-\lambda)\big)}.
\label{eq:radial-step1}
\end{align}

By \eqref{eq:weylinverse} at $g=\varphi^{n-1}_{k,\lambda}$ and $\mu=-\lambda$,
and by Corollary~\ref{cor:weyloflaguerre} at parameter $-\lambda$,
\begin{align*}
\varphi^{n-1}_{k,\lambda}(z) &= (2\pi)^{-n}|\lambda|^n\,
\overline{\mathrm{tr}\big(\pi_{-\lambda}(z,0)^*W_{-\lambda}(\varphi^{n-1}_{k,\lambda})\big)}  \\
&= (2\pi)^{-n}|\lambda|^n\cdot(2\pi)^n|\lambda|^{-n}\,
\overline{\mathrm{tr}\big(\pi_{-\lambda}(z,0)^*P_k(-\lambda)\big)}  \\
&= \overline{\mathrm{tr}\big(\pi_{-\lambda}(z,0)^*P_k(-\lambda)\big)}.
\end{align*}

Combining the above with \Cref{eq:radial-step1} gives, for every
$a=(\lambda,(2k+n)|\lambda|)\in\Omega$,
\begin{align*}
\FS(f)(a,z) = \overline{m_f(a^-)}\,\varphi^{n-1}_{k,\lambda}(z).
\end{align*}
This recovers, via the bridging identity, the interpretation of $\FS$
restricted to radial functions in terms of the spherical transform for the
convolution algebra of $U(n)$-invariant functions on $\Hn$
\cite[Section~4]{Thangavelu2023}.
\end{remark}

\begin{proposition}[Norm form] (\cite{Thangavelu2023})
\label{prop:norm}
For $f\in L^1\cap L^2(\Hn)$ and $a=(\lambda,(2k+n)|\lambda|)\in\Omega$,
$$
\int_{\Cn}\big|\FS(f)(a,z)\big|^2\,dz = (2\pi)^n|\lambda|^{-n}\,\big\|\hat f(-\lambda)P_k(-\lambda)\big\|_{HS}^2.
$$
\end{proposition}

\begin{proof}
Applying \eqref{eq:weylplancherel} with $g=\FS(f)(a,\cdot)$ and $\mu=-\lambda$,
\begin{align*}
(2\pi)^n \int_{\Cn} |\FS(f)(a,z)|^2\,dz &= \|W_{-\lambda}(\FS(f)(a,\cdot))\|_{HS}^2\,|\lambda|^n \\
&= (2\pi)^{2n}|\lambda|^{-n}\,\|\hat f(-\lambda)P_k(-\lambda)\|_{HS}^2,
\end{align*}
by Theorem~\ref{thm:main}, giving the claim.
\end{proof}

This recovers the previously known relation between the two transforms~\cite{Thangavelu2023}, in which they are compared only through $L^2(\Cn)$ norms, now obtained as an immediate consequence of the pointwise identity. The pointwise and operator forms above yield two further estimates not visible at the level of Proposition~\ref{prop:norm} alone.

\subsection{Comparing the Fourier bridge and the Weyl bridge}
\label{subsec:weylbridge-limited}

Theorem~\ref{thm:weylbridge} holds for an arbitrary $g\in L^1\cap L^2(\Cn)$,
with no reference to $\Hn$, and this is also its limitation. Two features
that make the bridging identity of Theorem~\ref{thm:main} productive
throughout Sections~\ref{sec:reconstruction}-\ref{sec:transport} are absent
at the level of the Weyl bridge.

First, $W_{S,\lambda,k}(g) = (2\pi)^n|\lambda|^{-n}P_k(-\lambda)g$ is cut down
by a fixed-rank projection of rank $d_k^n$ at each $k$. So questions about
compactness, Schatten-class membership, or trace-norm behaviour of
$W_{-\lambda}(W_{S,\lambda,k}(g))$ are answered trivially by the rank bound
alone, independently of any regularity of $g$. This is exactly the context in
which the classical theory of $W_\lambda$ (see e.g.\ \cite{Wong1998}) has its
strength, and that is lost in this reduction to a fixed-rank
range.

Second, a function $g\in L^1\cap L^2(\Cn)$ carries no central variable $t$ and no
relation to any other value of $\lambda$. So none of the $\Hn$-level mechanisms used in this paper has any analogue at the level of
Theorem~\ref{thm:weylbridge} alone. This includes translation covariance
(\Cref{eq:translationcovariance}), the group-convolution identity
(\Cref{eq:groupconv}), central-variable smoothness
(\Cref{lem:smoothdecay}), the sublaplacian relation underlying
\Cref{thm:weightedplancherel}, and dilation covariance on $\Hn$
(\Cref{rem:dilationcompatible}).

\begin{proposition}[Uniform bound from Hermite-level decay]
\label{prop:supbound}
Let $f\in L^1\cap L^2(\Hn)$ and suppose, for a.e.\ $\mu\in\Rstar$ and every
$k\in\N$,
$$
\|\hat f(\mu)P_k(\mu)\|_{HS} \leq C\,m\big((2k+n)|\mu|\big).
$$
Then, for every $a=(\lambda,(2k+n)|\lambda|)\in\Omega$,
$$
\sup_{z\in\Cn}\big|\FS(f)(a,z)\big| \;\leq\; C\,(d_k^n)^{1/2}\,m\big((2k+n)|\lambda|\big).
$$
\end{proposition}

\begin{proof}
Fix $a=(\lambda,(2k+n)|\lambda|)\in\Omega$ and write $T_k:=\hat f(-\lambda)P_k(-\lambda)$, an operator of rank at most $d_k^n$.

Since $(2k+n)|\mu|$ is unchanged under $\mu\mapsto-\mu$, the hypothesis at $\mu=-\lambda$ gives
$$
\|T_k\|_{HS} \leq C\,m\big((2k+n)|\lambda|\big).
$$

By Corollary~\ref{cor:pointwise}, $\FS(f)(a,z) = \mathrm{tr}\big(\pi_{-\lambda}(z,0)^* T_k\big)$. Since $\pi_{-\lambda}(z,0)$ is unitary,
\begin{equation}
\big|\FS(f)(a,z)\big| \leq \|T_k\|_1. \label{eq:supbound-1}
\end{equation}

As $\mathrm{rank}(T_k) \leq \mathrm{rank}(P_k(-\lambda)) = d_k^n$, Cauchy-Schwarz applied to the singular values of $T_k$ gives
\begin{equation}
\|T_k\|_1 \leq (d_k^n)^{1/2}\|T_k\|_{HS}. \label{eq:supbound-2}
\end{equation}

Combining the above with \eqref{eq:supbound-1} and \eqref{eq:supbound-2} gives
$$
\big|\FS(f)(a,z)\big| \leq (d_k^n)^{1/2}\,C\,m\big((2k+n)|\lambda|\big),
$$
uniformly in $z$.
\end{proof}

\begin{remark}[A self-referential sup bound]
\label{rem:selfref}
By the reproducing identity \eqref{eq:reproducing},
\begin{align*}
\big|\FS(f)(a,z)\big| &= (2\pi)^{-n}|\lambda|^n\,\big|\varphi^{n-1}_{k,\lambda} *_\lambda \FS(f)(a,\cdot)(z)\big| \\
&\leq (2\pi)^{-n}|\lambda|^n\,\|\varphi^{n-1}_{k,\lambda}\|_{\infty}\,\|\FS(f)(a,\cdot)\|_{L^1(\Cn)} \\
&= (2\pi)^{-n}|\lambda|^n\,\varphi^{n-1}_{k,\lambda}(0)\,\|\FS(f)(a,\cdot)\|_{L^1(\Cn)},
\end{align*}
by the normalised sup bound \eqref{eq:laguerresup}, where $\varphi^{n-1}_{k,\lambda}(0)=d_k^n$. Thus
\begin{equation*}
\sup_{z\in\Cn}\big|\FS(f)(a,z)\big| \;\leq\; (2\pi)^{-n}|\lambda|^n\,d_k^n\,\big\|\FS(f)(a,\cdot)\big\|_{L^1(\Cn)}, \qquad a=(\lambda,(2k+n)|\lambda|)\in\Omega.
\end{equation*}
Unlike the preceding results, this bound is self-referential and independent of the group Fourier transform.
\end{remark}

\begin{proposition}[Reverse bound]
\label{prop:reverse}
For $f\in L^1\cap L^2(\Hn)$ and $a=(\lambda,(2k+n)|\lambda|)\in\Omega$,
$$
\big\|\hat f(-\lambda)P_k(-\lambda)\big\|_{op} \;\leq\; (2\pi)^{-n}|\lambda|^n\,\big\|\FS(f)(a,\cdot)\big\|_{L^1(\Cn)},
$$
and $\FS(f)(a,\cdot)\in L^1(\Cn)$ for every such $f$ and $a$, with
$$
\big\|\FS(f)(a,\cdot)\big\|_{L^1(\Cn)} \leq \|f\|_{L^1(\Hn)}\,\big\|\varphi^{n-1}_{k,\lambda}\big\|_{L^1(\Cn)} < \infty.
$$
\end{proposition}

\begin{proof}
Applying \eqref{eq:weyll1} with $g=\FS(f)(a,\cdot)$ and $\mu=-\lambda$,
$$
\|W_{-\lambda}(\FS(f)(a,\cdot))\|_{op} \leq \|\FS(f)(a,\cdot)\|_{L^1(\Cn)}.
$$
By Theorem~\ref{thm:main}, the left side equals $(2\pi)^n|\lambda|^{-n}\|\hat f(-\lambda)P_k(-\lambda)\|_{op}$. Dividing both sides by $(2\pi)^n|\lambda|^{-n}$ gives the first inequality.

We have, by \eqref{eq:young} and \eqref{eq:sftdef},
\begin{align*}
\|\FS(f)(a,\cdot)\|_{L^1(\Cn)} &\leq \|f^{-\lambda}\|_{L^1(\Cn)}\,\|\varphi^{n-1}_{k,\lambda}\|_{L^1(\Cn)} \\
&\leq \|f\|_{L^1(\Hn)}\,\|\varphi^{n-1}_{k,\lambda}\|_{L^1(\Cn)},
\end{align*}
which is finite.
\end{proof}

\begin{remark}[Dependence of the constant on $k$]
\label{rem:kgrowth}
The constant $\|\varphi^{n-1}_{k,\lambda}\|_{L^1(\Cn)}$ in Proposition~\ref{prop:reverse} is finite for each fixed $k$, but it is not uniform in $k$. Writing the integral in radial form,
\begin{align*}
\big\|\varphi^{n-1}_{k,\lambda}\big\|_{L^1(\Cn)} &= \frac{2\pi^n}{(n-1)!}\int_0^\infty \Big|L_k^{n-1}\big(\tfrac{1}{2}|\lambda|r^2\big)\Big|\,e^{-\frac{1}{4}|\lambda|r^2}\,r^{2n-1}\,dr \\
&= C_n\,|\lambda|^{-n}\int_0^\infty \big|L_k^{n-1}(u)\big|\,u^{n-1}\,e^{-u/2}\,du \\
&\gtrsim |\lambda|^{-n}\left|\int_0^\infty L_k^{n-1}(u)\,u^{n-1}\,e^{-u/2}\,du\right| \\
&= C_n\,|\lambda|^{-n}\binom{k+n-1}{k} \\
&\sim C_n\,|\lambda|^{-n}\,k^{n-1} \qquad (k\to\infty),
\end{align*}
where the fourth line uses the classical Laplace-transform identity 
\begin{equation*}
\int_0^\infty e^{-u/2}L_k^\alpha(u)u^\alpha\,du = 2^{\alpha+1}(-1)^k\,\alpha!\binom{k+\alpha}{k}
\qquad\text{at } \alpha=n-1.
\end{equation*}
\end{remark}

\begin{corollary}[Unconditional pointwise-to-trace bound]
\label{cor:pointwisetrace}
For $f\in L^1\cap L^2(\Hn)$ and $a=(\lambda,(2k+n)|\lambda|)\in\Omega$,
$$
\sup_{z\in\Cn}\big|\FS(f)(a,z)\big| \;\leq\; (d_k^n)^{1/2}\,\big\|\hat f(-\lambda)P_k(-\lambda)\big\|_{HS}.
$$
\end{corollary}

\begin{proof}
As in the proof of Proposition~\ref{prop:supbound}, prior to its use of the Hermite-level decay hypothesis on $m$, we get
$$
\sup_{z\in\Cn}\big|\FS(f)(a,z)\big| \;\leq\; \big\|\hat f(-\lambda)P_k(-\lambda)\big\|_1 \;\leq\; (d_k^n)^{1/2}\,\big\|\hat f(-\lambda)P_k(-\lambda)\big\|_{HS}.
$$
Since neither step uses that hypothesis, this chain holds unconditionally.
\end{proof}

\begin{remark}[A two-sided estimate]
\label{rem:sandwich}
Combining Proposition~\ref{prop:reverse}, Corollary~\ref{cor:pointwisetrace}, and Proposition~\ref{prop:norm}, the sup-norm, $L^2(\Cn)$ norm, and $L^1(\Cn)$ norm of $\FS(f)(a,\cdot)$ are all mutually comparable with the operator norm $\|\hat f(-\lambda)P_k(-\lambda)\|_{op}$:
\begin{equation*}
(2\pi)^n|\lambda|^{-n}\,\big\|\hat f(-\lambda)P_k(-\lambda)\big\|_{op} \;\leq\; \big\|\FS(f)(a,\cdot)\big\|_{L^1(\Cn)},
\end{equation*}
\begin{equation*}
\sup_{z\in\Cn}\big|\FS(f)(a,z)\big| \;\leq\; (d_k^n)^{1/2}\,\big\|\hat f(-\lambda)P_k(-\lambda)\big\|_{HS},
\end{equation*}
\begin{equation*}
\big\|\hat f(-\lambda)P_k(-\lambda)\big\|_{HS} = (2\pi)^{-n/2}|\lambda|^{n/2}\,\|\FS(f)(a,\cdot)\|_{L^2(\Cn)},
\end{equation*}
the last of which is already known~\cite{Thangavelu2023}, recovered here as an immediate consequence of the pointwise bridging identity via Proposition~\ref{prop:norm}.
\end{remark}

Neither the reverse bound of Proposition~\ref{prop:reverse} nor the two-sided comparison of Corollary~\ref{cor:pointwisetrace} and Remark~\ref{rem:sandwich} below should be read as uniform in $k$. Both hold for each fixed $k$ separately, with no claim of a decay estimate on $\hat f(-\lambda)P_k(-\lambda)$ uniform over $k$.

\section{A Hermite-Level Spectral Identity and a General Multiplier Transfer}
\label{sec:spectralidentity}

\Cref{prop:norm} recovered the norm identity of \cite{Thangavelu2023} for
$\FS(f)(a,\cdot)$ as a consequence of the bridging identity. We now
expand the underlying operator $\hat f(-\lambda)P_k(-\lambda)$ in an
orthonormal basis. This gives a Hermite-level spectral identity. The
identity then yields a general multiplier transfer theorem.

\begin{theorem}
\label{thm:spectralidentity}
For $f\in L^1\cap L^2(\Hn)$, $\lambda\in\Rstar$, $k\in\N$, and $a=(\lambda,(2k+n)|\lambda|)$,
\begin{equation}
\int_{\Cn}\big|\FS(f)(a,z)\big|^2\,dz = (2\pi)^n|\lambda|^{-n}\sum_{|\alpha|=k}\big\|\hat f(-\lambda)\Phi^{-\lambda}_\alpha\big\|_2^2.
\label{eq:spectralidentity}
\end{equation}
\end{theorem}

\begin{proof}
By Proposition~\ref{prop:norm},
\begin{align*}
\int_{\Cn}\big|\FS(f)(a,z)\big|^2\,dz &= (2\pi)^n|\lambda|^{-n}\,\big\|\hat f(-\lambda)P_k(-\lambda)\big\|_{HS}^2 \\
&= (2\pi)^n|\lambda|^{-n}\sum_{|\alpha|=k}\big\|\hat f(-\lambda)\Phi^{-\lambda}_\alpha\big\|_2^2,
\end{align*}
since $\{\Phi^{-\lambda}_\alpha : |\alpha|=k\}$ is an orthonormal basis of the range of $P_k(-\lambda)$.
\end{proof}

\begin{corollary}[General multiplier transfer]
\label{cor:multiplier}
Let $m:[0,\infty)\to[0,\infty)$ be a Borel measurable function, and let $f\in L^1\cap L^2(\Hn)$ satisfy, for a.e.\ $\mu\in\Rstar$ and every $\alpha\in\N^n$,
$$
\big\|\hat f(\mu)\Phi^\mu_\alpha\big\|_2 \leq C\,m\big((2|\alpha|+n)|\mu|\big)
$$
for some constant $C$ independent of $\mu,\alpha$. Then, for every $a=(\lambda,(2k+n)|\lambda|)\in\Omega$,
$$
\int_{\Cn}\big|\FS(f)(a,z)\big|^2\,dz \leq C^2(2\pi)^n|\lambda|^{-n}\,d_k^n\,m\big((2k+n)|\lambda|\big)^2.
$$
\end{corollary}

\begin{proof}
Taking $|\alpha|=k$ and $\mu=-\lambda$, the hypothesis gives
$$
\big\|\hat f(-\lambda)\Phi^{-\lambda}_\alpha\big\|_2^2 \leq C^2\,m\big((2k+n)|\lambda|\big)^2.
$$
Combining the above with Theorem~\ref{thm:spectralidentity} gives
\begin{align*}
\int_{\Cn}\big|\FS(f)(a,z)\big|^2\,dz &= (2\pi)^n|\lambda|^{-n}\sum_{|\alpha|=k}\big\|\hat f(-\lambda)\Phi^{-\lambda}_\alpha\big\|_2^2 \\
&\leq (2\pi)^n|\lambda|^{-n}\,d_k^n\,C^2\,m\big((2k+n)|\lambda|\big)^2.
\end{align*}
\end{proof}

\begin{remark}
\label{rem:multiplier-selfcontained}
Corollary~\ref{cor:multiplier}'s proof uses only Theorem~\ref{thm:spectralidentity}. It makes no claim about vanishing, uniqueness, or the existence of functions attaining the stated bound. It only translates a Hermite-level decay hypothesis on $\hat f$ into a decay bound on $\FS(f)(a,\cdot)$. Proposition~\ref{prop:supbound} is its pointwise counterpart, obtained from the pointwise rather than the norm form of the bridging identity.
\end{remark}

\begin{remark}
\label{rem:dg-preview}
Corollary~\ref{cor:multiplier} is a norm-decay transfer statement at the level of individual Hermite blocks, and is not itself a boundedness theorem for a specific multiplier operator. The question of $L^p(\Hn)$-boundedness of SFT-side Fourier multiplier operators $T_m$ is treated directly in \cite{DG2026}, whose results we revisit from the bridging-identity perspective in Section~\ref{sec:multiplier-transfer} below.
\end{remark}

\section{Reconstruction and Plancherel Consistency}
\label{sec:reconstruction}

The bridging identity of \Cref{thm:main} relates $\FS(f)(a_k,\cdot)$ to
$\hat f(-\lambda)P_k(-\lambda)$ for a single fixed $k$. The next
proposition recovers $\hat f(-\lambda)$
itself from the full family $\{\FS(f)(a_k,\cdot)\}_k$.

\begin{proposition}[Reconstruction direction]
\label{prop:reconstruction}
For $f\in L^1\cap L^2(\Hn)$ and fixed $\lambda\in\Rstar$,
\begin{equation*}
\hat f(-\lambda) = (2\pi)^{-n}|\lambda|^n\sum_{k=0}^\infty W_{-\lambda}\big(\FS(f)(a_k,\cdot)\big), \qquad a_k:=(\lambda,(2k+n)|\lambda|),
\end{equation*}
the series converging in Hilbert-Schmidt norm.
\end{proposition}

\begin{proof}
By the Plancherel theorem for the group Fourier transform, $\hat f(-\lambda)\in S_2$ for a.e.\ $\lambda$. For every $k$, the operator $A_k:=\hat f(-\lambda)P_k(-\lambda)$ is of finite rank, and hence is Hilbert-Schmidt.

Using self-adjointness of $P_j(-\lambda)$ and $P_k(-\lambda)P_j(-\lambda)=0$ for $j\neq k$,
\begin{align*}
(A_j,A_k)_{HS} &= \mathrm{tr}(A_jA_k^*) \\
&= \mathrm{tr}\big(\hat f(-\lambda)P_j(-\lambda)P_k(-\lambda)\hat f(-\lambda)^*\big) = 0, \qquad j\neq k.
\end{align*}

For each $k$, choose an orthonormal basis of the range of $P_k(-\lambda)$. Taking the union over $k$ gives an orthonormal basis $\{e_i\}$ of $L^2(\R^n)$, with $\sum_k P_k(-\lambda)=I$. Then
\begin{align*}
\big\|\hat f(-\lambda)\big\|_{HS}^2 &= \sum_i \big\|\hat f(-\lambda)e_i\big\|_2^2 = \sum_{k=0}^\infty \sum_{|\alpha|=k} \big\|\hat f(-\lambda)\Phi^{-\lambda}_\alpha\big\|_2^2 \\
&= \sum_{k=0}^\infty \big\|A_k\big\|_{HS}^2 < \infty.
\end{align*}
The family $\{A_k\}_{k\in\N}$ is pairwise orthogonal in $S_2$, and $\sum_k\|A_k\|_{HS}^2<\infty$. By Pythagoras' theorem and completeness of $S_2$, we get that $\sum_{k=0}^\infty A_k$ converges in Hilbert-Schmidt norm to some $A\in S_2$. For each basis vector $e_i\in\mathrm{ran}(P_k(-\lambda))$ and for all $N\geq k$, the partial sums satisfy
\begin{equation*}
\sum_{j=0}^N A_j\,e_i = A_k e_i = \hat f(-\lambda)e_i,
\end{equation*}
so $Ae_i=\hat f(-\lambda)e_i$ for every $i$. Hence
\begin{equation*}
\sum_{k=0}^\infty A_k = \hat f(-\lambda),
\end{equation*}
the series converging in Hilbert-Schmidt norm.

By Theorem~\ref{thm:main}, $A_k=(2\pi)^{-n}|\lambda|^n\,W_{-\lambda}\big(\FS(f)(a_k,\cdot)\big)$, so
\begin{equation*}
\sum_{k=0}^\infty W_{-\lambda}\big(\FS(f)(a_k,\cdot)\big) = (2\pi)^n|\lambda|^{-n}\,\hat f(-\lambda),
\end{equation*}
the series converging in Hilbert-Schmidt norm. This gives the claim.
\end{proof}

In the following result, the classical Plancherel theorem for the GFT is derived from the Plancherel theorem for the SFT~\cite[Thm.~1.2]{Thangavelu2023}, via the pointwise bridging identity.

\begin{corollary}[Plancherel consistency]
\label{cor:plancherelconsistency}
For $f\in L^1\cap L^2(\Hn)$,
\begin{equation*}
\int_{-\infty}^\infty \big\|\hat f(\lambda)\big\|_{HS}^2\,|\lambda|^n\,d\lambda = (2\pi)^{n+1} \int_{\Hn}|f(z,t)|^2\,dz\,dt.
\end{equation*}
\end{corollary}

\begin{proof}
From Theorem~\ref{thm:spectralidentity},
\begin{equation*}
\int_{\Cn}\big|\FS(f)(a,z)\big|^2\,dz = (2\pi)^n|\lambda|^{-n}\sum_{|\alpha|=k}\big\|\hat f(-\lambda)\Phi^{-\lambda}_\alpha\big\|_2^2.
\end{equation*}
Summing over $k$, and using that $\{\Phi^{-\lambda}_\alpha\}_{\alpha\in\N^n}$ is a complete orthonormal basis of $L^2(\R^n)$,
\begin{equation*}
\sum_{k=0}^\infty\int_{\Cn}\big|\FS(f)(a_k,z)\big|^2\,dz = (2\pi)^n|\lambda|^{-n}\big\|\hat f(-\lambda)\big\|_{HS}^2.
\end{equation*}

Combining this with the definition of the fan measure~\eqref{eq:fanmeasure},
\begin{align*}
\int_\Omega\int_{\Cn}\big|\FS(f)(a,z)\big|^2\,dz\,d\nu(a) &= (2\pi)^{-2n-1}\int_{-\infty}^\infty \sum_{k=0}^\infty\int_{\Cn}\big|\FS(f)(a_k,z)\big|^2\,dz \;|\lambda|^{2n}\,d\lambda \\
&= (2\pi)^{-2n-1}\int_{-\infty}^\infty (2\pi)^n|\lambda|^{-n}\big\|\hat f(-\lambda)\big\|_{HS}^2\,|\lambda|^{2n}\,d\lambda \\
&= (2\pi)^{-n-1}\int_{-\infty}^\infty |\lambda|^n\,\big\|\hat f(-\lambda)\big\|_{HS}^2\,d\lambda.
\end{align*}

By the Plancherel theorem for the Strichartz Fourier transform~\cite[Thm.~1.2]{Thangavelu2023}, the left side equals $\int_{\Hn}|f(z,t)|^2\,dz\,dt$, so
\begin{align*}
\int_{\Hn}|f(z,t)|^2\,dz\,dt &= (2\pi)^{-n-1}\int_{-\infty}^\infty |\lambda|^n\,\big\|\hat f(-\lambda)\big\|_{HS}^2\,d\lambda \\
&= (2\pi)^{-n-1}\int_{-\infty}^\infty |\lambda|^n\,\big\|\hat f(\lambda)\big\|_{HS}^2\,d\lambda,
\end{align*}
which is the stated identity.
\end{proof}

\begin{remark}[The endpoint $p=2$ of the Hausdorff-Young inequality]
\label{rem:endpoint}
At $p=2$,~\cite[Thm.~3.1]{DG2026} reduces to the Plancherel identity for
$\FS$. This case is already contained in \Cref{cor:plancherelconsistency}
above. Summing the spectral identity of \Cref{thm:spectralidentity} over
$k\in\mathbb N$ and integrating against the fan measure recovers Plancherel
for both the group Fourier transform and the Strichartz Fourier transform simultaneously.
\end{remark}

\section{The Strichartz Fourier Transform of the Heat Kernel}
\label{sec:heatkernel}

Let $p_t$ denote the heat kernel for the sublaplacian $\mathcal{L}$ on $\Hn$, so that $\hat p_t(\lambda) = e^{-tH(\lambda)}$ (\cite[Section~2.6]{Thangavelu1998}). Since $H(\lambda)\Phi^\lambda_\alpha = (2|\alpha|+n)|\lambda|\Phi^\lambda_\alpha$, the group-side transform of $p_t$ acts on each eigenspace by the scalar
\begin{equation*}
\hat p_t(\lambda)P_k(\lambda) = e^{-t(2k+n)|\lambda|}P_k(\lambda).
\end{equation*}

The following proposition computes the corresponding SFT-side transform in closed form, illustrating the mechanism of Theorem~\ref{thm:spectralidentity} on a classical example.

\begin{proposition}
\label{thm:heatkernel}
For every $a=(\lambda,(2k+n)|\lambda|)\in\Omega$ and $t>0$,
\begin{equation*}
\int_{\Cn}\big|\FS(p_t)(a,z)\big|^2\,dz = (2\pi)^n|\lambda|^{-n}\,d_k^n\,e^{-2t(2k+n)|\lambda|}.
\end{equation*}
\end{proposition}

\begin{proof}
Since $H(\mu)\Phi^\mu_\alpha = (2|\alpha|+n)|\mu|\,\Phi^\mu_\alpha$,
\begin{equation*}
e^{-tH(\mu)}\Phi^\mu_\alpha = e^{-t(2|\alpha|+n)|\mu|}\,\Phi^\mu_\alpha,
\end{equation*}
so that
\begin{equation*}
\big\|\hat p_t(\mu)\Phi^\mu_\alpha\big\|_2 = e^{-t(2|\alpha|+n)|\mu|}.
\end{equation*}

Taking $\mu=-\lambda$ and $|\alpha|=k$,
\begin{equation*}
\big\|\hat p_t(-\lambda)\Phi^{-\lambda}_\alpha\big\|_2^2 = e^{-2t(2k+n)|\lambda|},
\end{equation*}
for each of the $d_k^n$ terms with $|\alpha|=k$. By Theorem~\ref{thm:spectralidentity},
\begin{align*}
\int_{\Cn}\big|\FS(p_t)(a,z)\big|^2\,dz &= (2\pi)^n|\lambda|^{-n}\sum_{|\alpha|=k}\big\|\hat p_t(-\lambda)\Phi^{-\lambda}_\alpha\big\|_2^2 \\
&= (2\pi)^n|\lambda|^{-n}\,d_k^n\,e^{-2t(2k+n)|\lambda|},
\end{align*}
which is the stated identity.
\end{proof}

\section{Hardy's and Ingham's Theorems for the Strichartz Fourier Transform}
\label{sec:classicaltheorems}

Here, we observe that the general multiplier transfer of Corollary~\ref{cor:multiplier} recovers, as immediate specialisations, the hypotheses of the following previously established results.

\begin{theorem}[Hardy's theorem for $\FS$, {\cite[Thm.~7.9]{Thangavelu2023}}]
\label{thm:hardy-sft}
Suppose $f\in L^1(\Hn)$ is nontrivial and $|f(z,t)|\leq c\,p_a(z,t)$. If
\begin{equation*}
|\lambda|^n\int_{\Cn}\big|\FS(f)(a,z)\big|^2\,dz \leq c\,d_k^n\,e^{-2b(2k+n)|\lambda|}
\end{equation*}
for every $(z,t)\in\Hn$ and $a=(\lambda,(2k+n)|\lambda|)\in\Omega$, then $f=0$ whenever $a<b$.
\end{theorem}

\begin{remark}
\label{rem:hardy-sft}
Taking $m(x)=e^{-bx}$ in Corollary~\ref{cor:multiplier} recovers the hypothesis of the above result.
\end{remark}

\begin{theorem}[Ingham's theorem for the group Fourier transform, \cite{BagchiGangulySarkarThangavelu2023}]
\label{thm:ingham-gft}
Let $\Phi$ be a nonnegative even function on $\mathbb{R}$ decreasing to $0$ at infinity. There
exists a compactly supported function $f$ on $\mathbb{H}^n$ whose group Fourier transform
satisfies the decay condition
\[
|\widehat f(\lambda)| \le c\, e^{-\sqrt{H(\lambda)}}\, \Phi\big(\sqrt{H(\lambda)}\big)
\]
if and only if $\displaystyle\int_1^\infty \Phi(t)\,t^{-1}\,dt < \infty$, where $H(\lambda)$
denotes the Hermite operator at parameter $\lambda$.
\end{theorem}

\begin{theorem}[Ingham's theorem for $\FS$, {\cite[Thm.~7.10]{Thangavelu2023}}]
\label{thm:ingham-sft}
Let $\Theta$ be a nonnegative even function on $\R$ decreasing to $0$ at infinity. There exists a nontrivial, compactly supported $f$ on $\Hn$ satisfying
\begin{equation*}
|\lambda|^n\int_{\Cn}\big|\FS(f)(a,z)\big|^2\,dz \leq c\,d_k^n\,e^{-2\sqrt{(2k+n)|\lambda|}\,\Theta(\sqrt{(2k+n)|\lambda|})}
\end{equation*}
for $a=(\lambda,(2k+n)|\lambda|)\in R_k$, if and only if $\int_1^\infty\Theta(t)\,t^{-1}\,dt<\infty$.
\end{theorem}

\begin{remark}
\label{rem:ingham-sft}
Taking $m(x)=e^{-\sqrt x\,\Theta(\sqrt x)}$ in Corollary~\ref{cor:multiplier} recovers the hypothesis of the above theorem.
\end{remark}

\section{A Kernel-Free Identification of SFT-Side
Fourier Multipliers}
\label{sec:multiplier-transfer}

In this section we show that the bridging identity of Theorem~\ref{thm:main}
gives a short, kernel-free route to identifying SFT-side Fourier
multiplier operators with classical joint spectral multipliers of $\mathcal L$
and $T$ on $\mathbb H^n$, recovering the operator-level content underlying the
$L^p$-boundedness theorem of~\cite{DG2026} without its explicit
convolution-kernel computation.

\subsection{SFT-side multipliers}

For a bounded function $m:\Omega\to\mathbb C$, following~\cite{DG2026}, define
the Fourier multiplier operator $T_m$ on $\mathcal S(\mathbb H^n)$ by
\[
\mathcal F_S(T_m f)(a,w) = m(a)\,\mathcal F_S(f)(a,w), \qquad a\in\Omega,\ w\in\mathbb C^n.
\]
(This agrees with the definition in~\cite{DG2026}, which is stated in terms of
the normalised transform $\widetilde f = c_{n,k}\mathcal F_S(f)$. Since $c_{n,k}$
is independent of $f$, it cancels from both sides of the defining relation and
the two formulations coincide.)

By the Plancherel identity for $\mathcal F_S$ \cite[Thm.~7.2]{Thangavelu2023},
\[
\|T_mf\|_{L^2(\mathbb H^n)}^2 = \int_\Omega\int_{\mathbb C^n} |m(a)|^2\,
|\mathcal F_S(f)(a,w)|^2\,dw\,d\nu(a) \le \|m\|_\infty^2\,\|f\|_{L^2(\mathbb H^n)}^2,
\]
so $T_m$ is bounded on $L^2(\mathbb H^n)$.

\subsection{The transfer identity}

Recall $H(\mu) = -\Delta + \mu^2|x|^2$ on $\mathbb R^n$, with spectral
decomposition $H(\mu) = \sum_{k=0}^\infty (2k+n)|\mu|\,P_k(\mu)$, where
$P_k(\mu)$ is the orthogonal projection onto the $k$-th Hermite eigenspace.
Since $H(\mu)$ depends on $\mu$ only through $\mu^2$, $H(\mu)=H(-\mu)$ and
consequently $P_k(\mu)=P_k(-\mu)$ for every $k$. We use this repeatedly
below. For bounded $m$, define the bounded operator
\[
m\big(H(\mu)\big) := \sum_{k=0}^\infty m\big(\mu,(2k+n)|\mu|\big)\,P_k(\mu),
\qquad \|m(H(\mu))\|_{op}\le \|m\|_\infty.
\]
Note that $m(H(\mu))$ is not a function of the operator $H(\mu)$ alone. It
is built from the pair $(\mu,P_k(\mu))$, with $\mu$ entering $m$'s first
argument explicitly. Consequently $m(H(\mu))$ and $m(H(-\mu))$ need not
agree, even though $H(\mu)=H(-\mu)$ as operators, unless $m$ is even in its
first argument.

Note that the identity $\widehat f(\lambda)=W_\lambda(f^\lambda)$ holds good for functions $f \in L2(\Hn)$. Hence The statements and the proofs of ~\Cref{thm:weylbridge}, ~\Cref{thm:main}, and ~\Cref{cor:pointwise} extend from $f,g\in L^1\cap L^2$ to $f,g\in L^2$, by a density argument.

\begin{theorem}[Multiplier transfer identity]
\label{thm:multiplier-transfer}
Let $m:\Omega\to\mathbb C$ be a bounded function and let $f\in\mathcal S(\mathbb H^n)$.
Then for a.e.\ $\mu\in\mathbb R^*$,
\[
\widehat{T_mf}(\mu) = \widehat f(\mu)\, m\big(H(-\mu)\big).
\]
\end{theorem}

\begin{proof}
Fix $\mu\in\mathbb R^*$ for which $\widehat f(\mu)$ and $\widehat{T_mf}(\mu)$
are Hilbert-Schmidt, which holds for a.e.\ $\mu$ since
$f,T_mf\in L^2(\mathbb H^n)$. Fix $k\ge0$ and write
$a_k:=(-\mu,(2k+n)|\mu|)$.

By (the above mentioned extension of) Theorem~\ref{thm:main}, applied to $T_mf$ at $a_k$,
\begin{equation}
W_{\mu}\big(\mathcal F_S(T_mf)(a_k,\cdot)\big)
= (2\pi)^n|\mu|^{-n}\,\widehat{T_mf}(\mu)\,P_k(\mu),
\label{eq:mt-23}
\end{equation}
and applied to $f$ at $a_k$,
\begin{equation}
W_{\mu}\big(\mathcal F_S(f)(a_k,\cdot)\big)
= (2\pi)^n|\mu|^{-n}\,\widehat f(\mu)\,P_k(\mu).
\label{eq:mt-24}
\end{equation}

Since $\mathcal F_S(T_mf)(a_k,\cdot) = m(a_k)\,\mathcal F_S(f)(a_k,\cdot)$ as
functions on $\mathbb C^n$, and $W_{\mu}$ is linear,
\[
W_{\mu}\big(\mathcal F_S(T_mf)(a_k,\cdot)\big)
= m(a_k)\,W_{\mu}\big(\mathcal F_S(f)(a_k,\cdot)\big).
\]

Combining the above with \eqref{eq:mt-23} and \eqref{eq:mt-24},
\[
\widehat{T_mf}(\mu)\,P_k(\mu) = m(a_k)\,\widehat f(\mu)\,P_k(\mu),
\qquad k = 0,1,2,\dots.
\]

Let $\psi\in L^2(\mathbb R^n)$ and set $\psi_k := P_k(\mu)\psi$, so that
$\psi = \sum_k \psi_k$, since $\{P_k(\mu)\}_{k\ge0}$ resolves the identity.
Applying the per-$k$ relation termwise and using continuity of the bounded
operators $\widehat{T_mf}(\mu)$ and $\widehat f(\mu)$,
\[
\widehat{T_mf}(\mu)\psi
= \sum_{k=0}^\infty \widehat{T_mf}(\mu)\psi_k
= \sum_{k=0}^\infty m(a_k)\,\widehat f(\mu)\psi_k
= \widehat f(\mu)\Big(\sum_{k=0}^\infty m(a_k) P_k(\mu)\Big)\psi.
\]

Since $a_k=(-\mu,(2k+n)|\mu|)$, and $P_k(\mu)=P_k(-\mu)$ for every $k$, so
that the $m$- and $P_k$-arguments match,
\[
\sum_{k=0}^\infty m(a_k) P_k(\mu)
= \sum_{k=0}^\infty m\big(-\mu,(2k+n)|\mu|\big)P_k(-\mu)
= m\big(H(-\mu)\big),
\]
the sum converging strongly since $m$ is bounded.

As $\psi$ was arbitrary, $\widehat{T_mf}(\mu) = \widehat f(\mu)\,m(H(-\mu))$,
which is the claim.
\end{proof}

\subsection{A Kernel-Free Identification of SFT-side Fourier Multipliers}

Theorem~\ref{thm:multiplier-transfer} identifies $T_m$ with the classical
joint spectral multiplier of $\mathcal L$ and $T$ on $\mathbb H^n$, taken
with reflected symbol $\widetilde m(\lambda,\tau):=m(-\lambda,\tau)$. Here $T_m$
is defined purely in terms of the Strichartz Fourier transform. Its group Fourier transform satisfies
\[
\widehat{T_m f}(\mu) = \widehat f(\mu)\, m(H(-\mu)),
\]
which is the same operator class treated by M\"uller, Ricci, and
Stein~\cite{MRS1,MRS2}.

This identification is obtained without constructing an explicit convolution
kernel for $T_m$. The proof in~\cite{DG2026} instead proceeds by first computing
the kernel
\begin{align}
K(z,t) = (2\pi)^{-n-1}\int_{-\infty}^\infty \sum_{k=0}^\infty |\lambda|^n\,
m(\lambda,(2k+n)|\lambda|)\,\varphi_{k,\lambda}^{n-1}(z)\,e^{i\lambda t}\,d\lambda
\label{eq:kernelformula}
\end{align}
by direct computation. It then matches this kernel against the one
in~\cite[Thm.~2.2]{MRS1}.

\begin{corollary}[{Recovers \cite[Thm.~5.1]{DG2026}}]
\label{cor:dg-recovered}
Let $m$ be a bounded function on $\Omega$ such that
\[
\left| (k\Delta)^\alpha \Big(\lambda\frac{\partial}{\partial\lambda}\Big)^\beta
m\big(\lambda,(2k+n)|\lambda|\big) \right| \le C,
\]
for all integers $\alpha,\beta\le N$, and $N$ sufficiently large, where
\begin{align*}
\Delta m\big(\lambda,(2k+n)|\lambda|\big) := m\big(\lambda,(2k+n)|\lambda|\big) -
m\big(\lambda,(2(k-1)+n)|\lambda|\big).
\end{align*}
Then $T_m$ extends to a bounded operator on
$L^p(\mathbb H^n)$ for every $1<p<\infty$.
\end{corollary}

\begin{proof}
By \Cref{thm:multiplier-transfer}, $T_m$ is the joint spectral multiplier
of $\mathcal L$ and $T$ with reflected symbol
$\widetilde m(\lambda,\tau):=m(-\lambda,\tau)$. The stated hypothesis on $m$
transfers unchanged to $\widetilde m$. Indeed,
\[
(\lambda\partial_\lambda)^\beta\widetilde m(\lambda,\tau) =
\big[(\lambda'\partial_{\lambda'})^\beta m\big](\lambda',\tau) \Big|_{\lambda'=-\lambda},
\]
and $(k\Delta)^\alpha$ acts only on the $k$-variable. So $\widetilde m$ satisfies
the same bound with the same constants $C$ and $N$. This matches the hypothesis
of~\cite[Thm.~2.2]{MRS1}, which gives $L^p(\mathbb H^n)$-boundedness of $T_m$
for every $1<p<\infty$.
\end{proof}

\begin{remark}
\label{rem:mrs-caveat}
The identification in \Cref{thm:multiplier-transfer} shows that $T_m$ coincides,
as an operator, with $\widetilde m(\mathcal{L}, iT)$, the joint spectral multiplier of
the reflected symbol $\widetilde m(\lambda,\tau):=m(-\lambda,\tau)$. This is the same as
defined by M\"uller-Ricci-Stein via the joint spectral theorem for the commuting
operators $\mathcal{L}$ and $T$ \cite[eq.~(1.1)]{MRS1}, transferred to $\mathbb{H}^n$ via
\cite[Lemma~2.1]{MRS1}. The reflection $\lambda\mapsto-\lambda$ leaves the
discrete-and-continuous differential condition on the symbol unchanged, as noted in
the proof of \Cref{cor:dg-recovered}. So it carries no consequence for which
functions $m$ the theorem applies to.

The convolution kernel plays no role in defining $T_m$. It enters only afterward, to
verify this hypothesis for a specific multiplier, as in \cite{MRS1,Stein1995}. The
kernel-matching argument of~\cite{DG2026} follows the same pattern. With the hypothesis
verified, \cite[Thm.~2.2]{MRS1} applies to $\widetilde m$ and gives the multiplier
result for $\FS$ directly, via the pointwise bridge identity.
\end{remark}

The following corollary recovers~\cite[Lemma~2.5]{DG2026}, by a different
route. The proof given in~\cite{DG2026} relies on a direct computation with
the defining integral of $\FS$, whereas the present proof follows
immediately from \Cref{thm:multiplier-transfer} together with the
elementary covariance~\Cref{eq:translationcovariance} of the group Fourier
transform under translation.

\begin{corollary}[{Translation invariance of $T_m$, recovering \cite[Lemma~2.5]{DG2026}}]
\label{cor:translation-invariance}
Let $m:\Omega\to\mathbb C$ be bounded and let $f\in\mathcal S(\mathbb H^n)$. Then,
\begin{align*}
\tau_{(u,s)}\big(T_mf\big) = T_m\big(\tau_{(u,s)}f\big),
\end{align*}
where $\tau_{(u,s)}g(z,t) := g\big((u,s)^{-1}(z,t)\big)$ denotes left translation,
for $(u,s)\in\mathbb H^n$.
\end{corollary}

\begin{proof}
By Theorem~\ref{thm:multiplier-transfer}, $\widehat{T_mf}(\mu) =
\widehat f(\mu)\,m(H(-\mu))$ for a.e.\ $\mu$, where $m(H(-\mu))$ does not depend
on $f$. Recall the translation-covariance property \eqref{eq:translationcovariance}
of the group Fourier transform,
\begin{align*}
\widehat{\tau_{(u,s)}g}(\mu) = \pi_\mu(u,s)\,\widehat g(\mu),
\qquad g\in L^1\cap L^2(\mathbb H^n).
\end{align*}
Applying this to $g = T_mf$, and using
Theorem~\ref{thm:multiplier-transfer} again with $f$ replaced by
$\tau_{(u,s)}f$, we get
\begin{align}
\widehat{\tau_{(u,s)}(T_mf)}(\mu) &= \pi_\mu(u,s)\,\widehat{T_mf}(\mu) \notag\\
&= \pi_\mu(u,s)\,\widehat f(\mu)\,m(H(-\mu)), \label{eq:tau-Tmf}
\end{align}
\begin{align}
\widehat{T_m(\tau_{(u,s)}f)}(\mu) &= \widehat{\tau_{(u,s)}f}(\mu)\,m(H(-\mu)) \notag\\
&= \pi_\mu(u,s)\,\widehat f(\mu)\,m(H(-\mu)). \label{eq:Tm-tauf}
\end{align}
Comparing \eqref{eq:tau-Tmf} and \eqref{eq:Tm-tauf}, and using injectivity of
the group Fourier transform on $L^1\cap L^2(\mathbb H^n)$, we get
$\tau_{(u,s)}(T_mf) = T_m(\tau_{(u,s)}f)$.
\end{proof}

\section{Positivity and Smoothness Transfer}
\label{sec:further}

In this section we record two further, self-contained consequences of the
bridging identity, independent of Section~\ref{sec:multiplier-transfer}, namely, a
positivity transfer, and a decay estimate for $\mathcal F_S(f)$ along a fixed
ray $R_k$ obtained from smoothness of $f$ in the central variable $t$.

One of the standard ways to produce a function of positive type on a locally compact group $G$ is to set $f = g^* * g$ for $g \in L^1 \cap L^2(G)$. Here we take $G = \mathbb{H}^n$, and show that the Strichartz Fourier transform of such a function is nonnegative at $z = 0$.

\subsection{Positivity transfer}

\begin{proposition}[Positivity transfer]
\label{prop:positivity}
Let $g\in L^1\cap L^2(\Hn)$ be such that $f:=g^**g\in L^1\cap L^2(\Hn)$,
where $g^*(z,t):=\overline{g(-z,-t)}$. Then, for every
$a=(\lambda,(2k+n)|\lambda|)\in\Omega$,
$$
\FS(f)(a,0) \;\ge\; 0.
$$
\end{proposition}

\begin{proof}
By~\Cref{eq:groupconv} at $\mu=-\lambda$,
\begin{align*}
\widehat f(-\lambda) = \widehat{g^**g}(-\lambda) = \widehat{g^*}(-\lambda)\,\widehat g(-\lambda)
= \widehat g(-\lambda)^*\,\widehat g(-\lambda) \;\ge\; 0
\end{align*}
as a bounded operator on $L^2(\R^n)$.

Fix $a=(\lambda,(2k+n)|\lambda|)\in\Omega$. Since $\pi_{-\lambda}(0,0)=I$,
\Cref{cor:pointwise} at $z=0$ gives
\begin{align*}
\FS(f)(a,0) = \overline{\mathrm{tr}\big(\widehat f(-\lambda)P_k(-\lambda)\big)}.
\end{align*}
Since $P_k(-\lambda)^2=P_k(-\lambda)=P_k(-\lambda)^*$,
\begin{align*}
\mathrm{tr}\big(\widehat f(-\lambda)P_k(-\lambda)\big)
= \mathrm{tr}\big(P_k(-\lambda)\,\widehat f(-\lambda)\,P_k(-\lambda)\big).
\end{align*}
Since $\widehat f(-\lambda)\ge0$, the operator
$P_k(-\lambda)\widehat f(-\lambda)P_k(-\lambda)$ is positive and of finite rank.
So its trace is a nonnegative real number and thus
\begin{align*}
\FS(f)(a,0) = \mathrm{tr}\big(P_k(-\lambda)\,\widehat f(-\lambda)\,P_k(-\lambda)\big) \ge 0.
\end{align*}
\end{proof}

\begin{remark}
The proof above establishes nonnegativity only at $z=0$. By
\Cref{cor:pointwise}, the self-adjointness argument used above relies
on $\pi_{-\lambda}(0,0)=I$. For $z\ne0$, $\pi_{-\lambda}(z,0)$ is a
nontrivial unitary, and this argument no longer applies. The proof gives no
information about $\FS(f)(a,z)$ away from $z=0$.
\end{remark}

\subsection{Decay from smoothness in the central variable}

\begin{lemma}
\label{lem:smoothdecay}
Let $f\in C^N(\Hn)$ with $\partial_t^jf\in L^1\cap L^2(\Hn)$ for
$0\le j\le N$. Then, for every $\mu\in\Rstar$,
\begin{align*}
\big\|\widehat f(\mu)\big\|_{op} \;\le\; \|\partial_t^Nf\|_{L^1(\Hn)}\,|\mu|^{-N}.
\end{align*}
\end{lemma}

\begin{proof}
Since $\pi_\mu(z,t)=e^{i\mu t}\pi_\mu(z,0)$, integration by parts in $t$ gives
$\widehat{\partial_t g}(\mu) = -i\mu\,\widehat g(\mu)$ whenever
$g,\partial_t g\in L^1(\Hn)$. Repeating this yields
$\widehat{\partial_t^Nf}(\mu) = (-i\mu)^N\widehat f(\mu)$. Thus
\begin{align*}
\big\|\widehat f(\mu)\big\|_{op} = |\mu|^{-N}\big\|\widehat{\partial_t^Nf}(\mu)\big\|_{op}
\le |\mu|^{-N}\|\partial_t^Nf\|_{L^1(\Hn)}.
\end{align*}
\end{proof}

\begin{proposition}[Decay of $\FS$ from central-variable smoothness]
\label{prop:smoothdecay}
Let $f\in C^N(\Hn)$ with $\partial_t^jf\in L^1\cap L^2(\Hn)$ for
$0\le j\le N$. Then, for every
$a=(\lambda,(2k+n)|\lambda|)\in\Omega$,
$$
\sup_{z\in\Cn}\big|\FS(f)(a,z)\big| \;\le\; \|\partial_t^Nf\|_{L^1(\Hn)}\,d_k^n\,|\lambda|^{-N}.
$$
\end{proposition}

\begin{proof}
Fix $a=(\lambda,(2k+n)|\lambda|)\in\Omega$ and write
$T_k:=\widehat f(-\lambda)P_k(-\lambda)$, an operator of rank at most $d_k^n$.

By \Cref{cor:pointwise}, $\FS(f)(a,z) = \overline{\mathrm{tr}(\pi_{-\lambda}(z,0)^*T_k)}$.
This gives
\begin{align*}
\big|\FS(f)(a,z)\big| = \big|\mathrm{tr}(\pi_{-\lambda}(z,0)^*T_k)\big| \le \|\pi_{-\lambda}(z,0)^*\|_{op}\,\|T_k\|_1 = \|T_k\|_1,
\end{align*}
for every $z\in\Cn$. So
\begin{align}
\sup_{z\in\Cn}\big|\FS(f)(a,z)\big| \le \|T_k\|_1. \label{eq:decay-i}
\end{align}

Since $T_k$ has rank at most $d_k^n$, Cauchy-Schwarz applied to the
singular values of $T_k$ gives
\begin{align}
\|T_k\|_1 \le (d_k^n)^{1/2}\|T_k\|_{HS}. \label{eq:decay-ii}
\end{align}

Using $\|P_k(-\lambda)\|_{HS} = \mathrm{tr}(P_k(-\lambda))^{1/2} = (d_k^n)^{1/2}$
and \Cref{lem:smoothdecay} at $\mu=-\lambda$,
\begin{align*}
\|T_k\|_{HS} &\le \|\widehat f(-\lambda)\|_{op}\,\|P_k(-\lambda)\|_{HS} \\
&\le \|\partial_t^Nf\|_{L^1(\Hn)}\,|\lambda|^{-N}\cdot(d_k^n)^{1/2} \\
&= \|\partial_t^Nf\|_{L^1(\Hn)}\,(d_k^n)^{1/2}|\lambda|^{-N}.
\end{align*}

Combining the above with \eqref{eq:decay-i} and \eqref{eq:decay-ii} gives
\begin{align*}
\sup_{z\in\Cn}\big|\FS(f)(a,z)\big| \le \|T_k\|_1
&\le (d_k^n)^{1/2}\|T_k\|_{HS} \\
&\le (d_k^n)^{1/2}\cdot\|\partial_t^Nf\|_{L^1(\Hn)}\,(d_k^n)^{1/2}|\lambda|^{-N} \\
&= \|\partial_t^Nf\|_{L^1(\Hn)}\,d_k^n\,|\lambda|^{-N}. \qedhere
\end{align*}
\end{proof}

\begin{remark}
\label{rem:smoothdecay-remark}
We observe that \Cref{prop:smoothdecay} and \Cref{prop:supbound} seem to give similar
bounds on $\FS(f)$, but they rest on different hypotheses and produce bounds
with different $k$-dependence. \Cref{prop:supbound}'s hypothesis bounds
$\|\widehat f(\mu)P_k(\mu)\|_{HS}$ by a function of the single combined
variable $A_k=(2k+n)|\mu|$. On the other hand, \Cref{lem:smoothdecay} controls
$\|\widehat f(\mu)\|_{op}$ uniformly in $k$, with no dependence on the
eigenvalue at all. The $k$-dependence in \Cref{prop:smoothdecay} enters only
through the generic rank bound $\|P_k(\mu)\|_{HS}=(d_k^n)^{1/2}$, applied
twice (once each to $T_k$ and $P_k(-\lambda)$). This is why the
resulting bound degrades in $k$ like $d_k^n$ rather than $(d_k^n)^{1/2}$ as
in \Cref{prop:supbound}. The decay in $|\lambda|$ is order-$N$ along
each fixed ray $R_k$, but the bound is not uniform across $k$.
\end{remark}

\section{A Weighted Plancherel Identity and Sobolev Spaces}
\label{sec:sobolev}

In this section we record a weighted identity, identifying a Hermite-weighted norm of
$\FS(f)$ on the fan with the Hilbert-Schmidt norm of $\hat f(\mu)H(\mu)^s$.
This operator norm is, in turn, the standard operator-side expression for the
Sobolev norm of $f$ associated to the sublaplacian $\mathcal L$.

\begin{lemma}
\label{lem:weightedorth}
For $\lambda\in\Rstar$, $s\ge0$, and $f\in L^1\cap L^2(\Hn)$,
$$
\sum_{k=0}^\infty \big((2k+n)|\lambda|\big)^{2s}\,\big\|\hat f(-\lambda)P_k(-\lambda)\big\|_{HS}^2
\;=\; \big\|\hat f(-\lambda)\,H(-\lambda)^s\big\|_{HS}^2,
$$
as an identity in $[0,\infty]$.
\end{lemma}

\begin{proof}
Write $A_k := \hat f(-\lambda)P_k(-\lambda)$.

Since $P_k(-\lambda)P_j(-\lambda) = 0$ for $k \neq j$,
\[
(A_k, A_j)_{HS} = \operatorname{tr}(A_j^* A_k)
= \operatorname{tr}\big(P_j(-\lambda)\hat f(-\lambda)^*\hat f(-\lambda)P_k(-\lambda)\big) = 0,
\qquad k \neq j.
\]
This uses only that the $P_k(-\lambda)$ project onto disjoint Hermite-index blocks.

Since $H(-\lambda)^s P_k(-\lambda) = \big((2k+n)|\lambda|\big)^s P_k(-\lambda)$ and
$\sum_k P_k(-\lambda) = I$ strongly,
\[
\hat f(-\lambda)H(-\lambda)^s = \sum_{k=0}^\infty \big((2k+n)|\lambda|\big)^s A_k,
\]
the series converging strongly on a dense domain. The operators $\big((2k+n)|\lambda|\big)^s A_k$ are mutually orthogonal. The Pythagorean theorem for Hilbert-Schmidt operators and Tonelli's theorem
 give
\[
\big\|\hat f(-\lambda)H(-\lambda)^s\big\|_{HS}^2
= \sum_{k=0}^\infty \big((2k+n)|\lambda|\big)^{2s}\|A_k\|_{HS}^2. 
\]
Here, all terms are nonnegative, so the above identity holds in $[0,\infty]$ regardless of
finiteness.\qedhere
\end{proof}

Under the group Fourier transform, the sublaplacian satisfies
$(\mathcal Lf)\,\widehat{\ }\,(\mu) = \hat f(\mu)H(\mu)$, as in \cite{Thangavelu1993}.
This relation is the basis for describing Sobolev-type spaces on $\Hn$ in
terms of operators. The quantity $\int\|\hat f(\mu)H(\mu)^s\|_{HS}^2\,d\mu$ is
such an operator-side expression, which measures the smoothness of $f$
relative to $\mathcal L$. The theorem below shows that a Hermite-weighted
$L^2$ quantity for $\FS(f)$ on the fan equals this same smoothness measure.

\begin{theorem}[Weighted Plancherel identity]
\label{thm:weightedplancherel}
For $f\in L^1\cap L^2(\Hn)$, $s\ge0$, and $a_k=(\lambda,(2k+n)|\lambda|)$,
\begin{align*}
&\int_{-\infty}^\infty\sum_{k=0}^\infty\big((2k+n)|\lambda|\big)^{2s}\int_{\Cn}\big|\FS(f)(a_k,z)\big|^2\,dz\,|\lambda|^n\,d\lambda \\
&\qquad=\; (2\pi)^n\int_{-\infty}^\infty\big\|\hat f(\mu)H(\mu)^s\big\|_{HS}^2\,d\mu,
\end{align*}
as an identity in $[0,\infty]$.
\end{theorem}

\begin{proof}
Fix $\lambda\in\R^*$ and $k\in\N$, and set $a_k=(\lambda,(2k+n)|\lambda|)$.
By \Cref{prop:norm},
\begin{align*}
\int_{\Cn}\big|\FS(f)(a_k,z)\big|^2\,dz
= (2\pi)^n|\lambda|^{-n}\big\|\hat f(-\lambda)P_k(-\lambda)\big\|_{HS}^2.
\end{align*}
Since every term is nonnegative, by Tonelli's theorem we get
\begin{align*}
\sum_{k=0}^\infty\big((2k+n)|\lambda|\big)^{2s}\int_{\Cn}\big|\FS(f)(a_k,z)\big|^2\,dz
&= (2\pi)^n|\lambda|^{-n}\sum_{k=0}^\infty\big((2k+n)|\lambda|\big)^{2s}\big\|\hat f(-\lambda)P_k(-\lambda)\big\|_{HS}^2 \\
&= (2\pi)^n|\lambda|^{-n}\big\|\hat f(-\lambda)H(-\lambda)^s\big\|_{HS}^2,
\end{align*}
by \Cref{lem:weightedorth}.

Multiplying both sides by $|\lambda|^n$ and integrating over $\lambda\in\R^*$,
again by Tonelli's theorem since every term is nonnegative, we get
\begin{align*}
&\int_{-\infty}^\infty\sum_{k=0}^\infty\big((2k+n)|\lambda|\big)^{2s}\int_{\Cn}\big|\FS(f)(a_k,z)\big|^2\,dz\,|\lambda|^n\,d\lambda \\
&\qquad=\; (2\pi)^n\int_{-\infty}^\infty\big\|\hat f(-\lambda)H(-\lambda)^s\big\|_{HS}^2\,d\lambda.
\end{align*}
Relabelling $\mu=-\lambda$ on the right gives the stated identity.
\end{proof}

\begin{remark}
\label{rem:s0-distinct}
At $s=0$, \Cref{thm:weightedplancherel} reads
\begin{align*}
\int_{-\infty}^\infty\Big[\sum_{k=0}^\infty\int_{\Cn}|\FS(f)(a_k,z)|^2\,dz\Big]|\lambda|^n\,d\lambda
= (2\pi)^n\int_{-\infty}^\infty\|\hat f(\mu)\|_{HS}^2\,d\mu.
\end{align*}
Here, on the left-hand side, the summation over $k$ is taken first, and the result is
integrated against $|\lambda|^n\,d\lambda$.
This is not the same identity as \Cref{cor:plancherelconsistency},
\begin{align*}
\int_{-\infty}^\infty\|\hat f(\lambda)\|_{HS}^2\,|\lambda|^n\,d\lambda
= (2\pi)^{n+1}\int_{\Hn}|f(z,t)|^2\,dz\,dt.
\end{align*}
In this case, the sum over $k$ and the integration over $\lambda$ are carried out together,
against the Heisenberg fan measure $d\nu(a)$, and the
Strichartz Plancherel theorem eliminates $\FS$ from the statement.
They are distinct consequences of Proposition~\ref{prop:norm}, obtained by
integrating against different measures.
\end{remark}

\section{Transport of Weighted Norm Inequalities to the Group Fourier Transform}
\label{sec:transport}

In this section we use the bridging identity of Corollary~\ref{cor:pointwise}
to transport several weighted norm inequalities for the Strichartz Fourier
transform \cite{DGPT2026} into statements about the classical,
operator-valued group Fourier transform $\hat f$. Throughout this section we
do not reprove any result of \cite{DGPT2026}. Each group Fourier transform
statement below is obtained from the SFT-side statement immediately
preceding it by substituting the pointwise bridging identity, in its
normalised form (Corollary~\ref{cor:normalisedbridge} below). In particular, we impose no hypothesis beyond what is already present
in the SFT-side statement being transported.

\subsection{The normalised Strichartz Fourier transform and the measure $d\nu_2$}

Following \cite{Thangavelu2023}, define the
\emph{normalised Strichartz Fourier transform}
\begin{equation}
\widetilde f(a,w) := c_{n,k}\,\FS(f)(a,w), \qquad a\in R_k,
\label{eq:normalisedsft}
\end{equation}
where $c_{n,k}:=\frac{k!(n-1)!}{(k+n-1)!}=(d_k^n)^{-1}$. The results of
\cite{DGPT2026} are stated in terms of $\widetilde f$ and a corresponding
normalised measure $d\nu_2$ on $\Omega$, defined by
\begin{equation}
\int_\Omega \phi(a)\,d\nu_2(a) := (2\pi)^{-2n-1}\int_{-\infty}^\infty
\sum_{k=0}^\infty c_{n,k}^{-2}\,\phi\big(\lambda,(2k+n)|\lambda|\big)\,|\lambda|^{2n}\,d\lambda,
\label{eq:nu2}
\end{equation}
The Plancherel theorem for $\FS$, restated in terms of this measure in \cite{Thangavelu2023}, is
\begin{align*}
\int_{\Hn}|f(z,t)|^2\,dz\,dt = \int_\Omega\int_{\Cn}\big|\widetilde f(a,w)\big|^2\,dw\,d\nu_2(a).
\end{align*}

We now obtain a normalised pointwise bridge identity.

\begin{corollary}[Normalised pointwise bridging identity]
\label{cor:normalisedbridge}
For $f\in L^1\cap L^2(\Hn)$ and $a=(\lambda,(2k+n)|\lambda|)\in R_k$,
\begin{equation}
\widetilde f(a,w) = \overline{c_{n,k}\,\mathrm{tr}\Big(\pi_{-\lambda}(w,0)^*\,\hat f(-\lambda)\,P_k(-\lambda)\Big)}.
\label{eq:normalisedbridge}
\end{equation}
\end{corollary}

\begin{proof}
By \Cref{cor:pointwise}, for a.e. $a=(\lambda,(2k+n)|\lambda|)\in R_k$ and a.e. $w\in\Cn$,
\begin{align*}
\FS(f)(a,w) = \overline{\mathrm{tr}\Big(\pi_{-\lambda}(w,0)^*\,\hat f(-\lambda)\,P_k(-\lambda)\Big)}.
\end{align*}
By the definition of the normalised Strichartz Fourier transform, this gives
\begin{align*}
\widetilde f(a,w) = c_{n,k}\,\FS(f)(a,w)
= \overline{c_{n,k}\,\mathrm{tr}\Big(\pi_{-\lambda}(w,0)^*\,\hat f(-\lambda)\,P_k(-\lambda)\Big)}.
\end{align*}
\end{proof}

We use the above corollary to substitute for $\widetilde f$
in each of the results below.

\subsection{Pitt's inequality}

Decreasing rearrangements and interpolation arguments rely on comparing the
nonnegative real numbers $|f(x)|$, so they apply to scalar-valued functions.
This comparison is not available for the group Fourier transform $\hat
f(\lambda)$, which is operator-valued, so these tools cannot be applied to
it directly. This is overcome by using the scalar-valued Strichartz Fourier
transform, which \cite{DGPT2026} uses to develop weighted inequalities for
$\FS$, namely Pitt's inequality, a Heisenberg-Pauli-Weyl principle, and
Paley's inequality, on the SFT-side.

The bridging identity lets these results flow back as companions on the
group Fourier transform side. This subsection, and the two that follow it,
show that each transports mechanically, by direct substitution of
\Cref{cor:normalisedbridge}, with no new hypotheses. In particular,
\Cref{thm:pitt-groupft} below gives a Pitt's inequality for the
operator-valued transform itself. Rearrangement-based methods are built for
scalar-valued functions, not operator-valued ones, and hence cannot reach this
statement directly. However, this becomes available once the Strichartz Fourier transform version of the result is combined with the pointwise bridge identity.

Let $u,v$ be nonnegative measurable weights on $\Omega\times\Cn$ and $\Hn$
respectively. Let $U=u^*$ denote the decreasing rearrangement of $u$ with
respect to $d\nu_2(a)\,dw$ on $\Omega\times\Cn$, and let $1/V=(1/v)^*$ denote
the decreasing rearrangement of $1/v$ with respect to $dz\,dt$ on $\Hn$. We
assume $u,v$ satisfy the condition
\begin{align}
\sup_{s>0}\left(\int_0^{1/s} U(t)^q\,dt\right)^{1/q}
\left(\int_0^s V(t)^{-p'}\,dt\right)^{1/p'} < \infty,
\label{eq:decreasingrearrangement}
\end{align}
which is \cite[(3.1)]{DGPT2026}.

\begin{theorem}[Pitt's inequality for $\FS$, {\cite[Thm.~3.1]{DGPT2026}}]
\label{thm:pitt-sft}
Let $1\le p\le q\le\infty$, $p<\infty$. Under the condition (\ref{eq:decreasingrearrangement}) on $u,v$,
there is a constant $C$ such that for all $f\in\mathcal S(\Hn)$,
\begin{align*}
\left(\int_\Omega\int_{\Cn}\big|u(a,w)\,\widetilde f(a,w)\big|^q\,dw\,d\nu_2(a)\right)^{1/q}
\le C\left(\int_{\Hn}|v(z,t)f(z,t)|^p\,dz\,dt\right)^{1/p}.
\end{align*}
\end{theorem}

Substituting  from \Cref{eq:normalisedbridge} for $\widetilde f(a,w)$ in
the above, we get the following result.

\begin{theorem}[Pitt's inequality for the group Fourier transform]
\label{thm:pitt-groupft}
Let $1\le p\le q\le\infty$, $p<\infty$, and let $u,v$ satisfy condition
\eqref{eq:decreasingrearrangement}. Then, for every $f\in\mathcal S(\Hn)$,
\begin{align*}
&\left(\int_\Omega\int_{\Cn}\Big|u(a,w)\,c_{n,k}\,\mathrm{tr}\big(\pi_{-\lambda}(w,0)^*\hat f(-\lambda)P_k(-\lambda)\big)\Big|^q\,dw\,d\nu_2(a)\right)^{1/q} \\
&\qquad\qquad\qquad\qquad\qquad\le C\left(\int_{\Hn}|v(z,t)f(z,t)|^p\,dz\,dt\right)^{1/p},
\end{align*}
where $a=(\lambda,(2k+n)|\lambda|)\in R_k$ and $C$ is the constant of
\Cref{thm:pitt-sft}.
\end{theorem}

\subsection{A Heisenberg-Pauli-Weyl uncertainty principle}

\begin{theorem}[HPW uncertainty principle for $\FS$; \cite{DGPT2026}]
\label{thm:hpw-sft}
Let $1\le p,q\le\infty$, $p<\infty$, and let $u,v$ satisfy condition
\eqref{eq:decreasingrearrangement}. Then, for every $f\in C_0^\infty(\Hn)$,
\begin{align*}
\int_{\Hn}|f(z,t)|^2\,dz\,dt
\le{}& C\left(\int_\Omega\int_{\Cn}\big|\lambda\,u^{-1}(a,w)\,\widetilde f(a,w)\big|^{q'}\,dw\,d\nu_2(a)\right)^{1/q'} \\
&\quad \quad \times\left(\int_{\Hn}|t\,v(z,t)f(z,t)|^p\,dz\,dt\right)^{1/p}.
\end{align*}
\end{theorem}

Combined with \Cref{cor:normalisedbridge}, this gives the following theorem for the group Fourier transform. 

\begin{theorem}[Heisenberg-Pauli-Weyl uncertainty principle for the group Fourier transform]
\label{thm:hpw-groupft}
Let $1\le p,q\le\infty$, $p<\infty$, and let $u,v$ satisfy condition
\eqref{eq:decreasingrearrangement}. Then, for every $f\in C_0^\infty(\Hn)$,
\begin{align*}
\int_{\Hn}|f(z,t)|^2\,dz\,dt
\le{}& C\left(\int_\Omega\int_{\Cn}\Big|\lambda\,u^{-1}(a,w)\,c_{n,k}\,\mathrm{tr}\big(\pi_{-\lambda}(w,0)^*\hat f(-\lambda)P_k(-\lambda)\big)\Big|^{q'}\,dw\,d\nu_2(a)\right)^{1/q'} \\
&\quad \quad\times\left(\int_{\Hn}|t\,v(z,t)f(z,t)|^p\,dz\,dt\right)^{1/p}.
\end{align*}
\end{theorem}

\subsection{Weight conditions}
\Cref{thm:pitt-groupft} inherits its validity from any pair of weights
$(u,v)$ for which the SFT-side inequality of \Cref{thm:pitt-sft} is known to hold. \cite{DGPT2026} supplies two further
supporting results:
\begin{itemize}
\item a necessary condition that a radial weight $v$ must satisfy for the
inequality to be possible at all,
\item explicit power-type weights for which the inequality is confirmed to
hold.
\end{itemize}
Both are statements purely about $(u,v)$, with $f$, $\widetilde f$, and
$\hat f$ playing no role. Since neither statement makes any reference to the
transform being used, they carry over to \Cref{thm:pitt-groupft} in the same form, without requiring any rephrasing in terms of $\hat f$. As these
conditions are long and involve additional notation, we refer the reader
to \cite{DGPT2026} for the precise statements.

\subsection{Dilation covariance and a necessary exponent relation}

For $r>0$, let $\delta_r$ denote the non-isotropic dilation on $\Hn$ given
by $\delta_r(z,t):=(rz,r^2t)$, and write $(\delta_rf)(z,t):=f(rz,r^2t)$ for
its action on functions. Let $Q:=2n+2$ denote the homogeneous dimension of
$\Hn$ with respect to this dilation.

\begin{theorem}[Dilation covariance of $\FS$, \cite{DGPT2026}]
\label{thm:dilation-sft}
For $f\in L^1\cap L^2(\Hn)$, $r>0$, and $a=(\lambda,(2k+n)|\lambda|)\in\Omega$,
\begin{align*}
\widetilde{\delta_rf}(a,z) = r^{-Q}\,\widetilde f\big(r^{-2}a,\,rz\big).
\end{align*}
\end{theorem}

\begin{theorem}[Dilation necessary condition for $\FS$; {\cite[Thm.~5.4.5]{DGPT2026}}]
\label{thm:dilationnecessary-sft}
Let $u,v$ be weights such that $\delta_rv=r^\alpha v$ and $D_ru=r^\beta u$,
where $D_rF(a,z):=F(r^2a,r^{-1}z)$. If Theorem~\ref{thm:pitt-sft} holds for
$u,v$, then
$$
\frac1p+\frac1q = 1-\frac{\alpha+\beta}{Q}.
$$
\end{theorem}

To transport \Cref{thm:dilation-sft}, and the necessary exponent
relation of the above result derived from it, we first record the
dilation covariance of the group Fourier transform itself.

For $\varphi\in L^2(\R^n)$, let $d_r\varphi(\xi):=\varphi(r\xi)$. Then, for
every $\mu\in\Rstar$,
\begin{align}
\widehat{\delta_rf}(\mu) = r^{-Q}\,d_r\circ\hat f(\mu/r^2)\circ d_r^{-1},
\qquad
d_r^{-1}\pi_\mu(z,0)^*d_r=\pi_{\mu/r^2}(rz,0)^*.
\label{eq:groupdilation}
\end{align}

As a consistency check, combining this with the
bridging identity reproduces Theorem~\ref{thm:dilation-sft}.

\begin{remark}[Compatibility with dilation]
\label{rem:dilationcompatible}
For $f\in L^1\cap L^2(\Hn)$, $r>0$, and $a=(\lambda,(2k+n)|\lambda|)\in\Omega$,
\begin{align*}
\widetilde{\delta_rf}(a,z) = r^{-Q}\,\widetilde f\big(r^{-2}a,\,rz\big).
\end{align*}
Indeed, since $H(\mu)d_r=r^2d_rH(\mu/r^2)$, we have
\begin{align*}
d_r^{-1}P_k(\mu)d_r=P_k(\mu/r^2).
\end{align*}
Applying Corollary~\ref{cor:normalisedbridge} to $\delta_r f$ and using~\Cref{eq:groupdilation}
together with cyclicity of the trace,
\begin{align*}
\widetilde{\delta_rf}(a,z)
&= \overline{c_{n,k}\,\mathrm{tr}\Big(\pi_{-\lambda}(z,0)^*\,r^{-Q}\,d_r\,
\hat f(-\lambda/r^2)\,P_k(-\lambda/r^2)\,d_r^{-1}\Big)} \\
&= r^{-Q}\,\overline{c_{n,k}\,\mathrm{tr}\Big(\pi_{-\lambda/r^2}(rz,0)^*\,
\hat f(-\lambda/r^2)\,P_k(-\lambda/r^2)\Big)} \\
&= r^{-Q}\,\widetilde f\big(r^{-2}a,\,rz\big),
\end{align*}
the last equality following from Corollary~\ref{cor:normalisedbridge} applied to $f$
at $(r^{-2}a,rz)$, noting $r^{-2}a\in R_k$ so $c_{n,k}$ is unchanged.
\end{remark}

\begin{theorem}[Dilation necessary condition for the group Fourier transform]
\label{thm:dilation-groupft}
Let $1\le p\le q\le\infty$, $p<\infty$, and let $u,v$ satisfy
condition~\eqref{eq:decreasingrearrangement}, together with
$\delta_rv=r^\alpha v$ and $D_ru=r^\beta u$ for every $r>0$, where
$D_rF(a,z):=F(r^2a,r^{-1}z)$. If Theorem~\ref{thm:pitt-groupft} holds for
$u,v$, then
\begin{align*}
\frac1p+\frac1q = 1-\frac{\alpha+\beta}{Q}.
\end{align*}
\end{theorem}

\begin{proof}
Applying Theorem~\ref{thm:pitt-groupft} to $\delta_rf$ gives
\begin{align}
\left(\int_\Omega\int_{\Cn}\Big|u(a,w)\,\widetilde{\delta_rf}(a,w)\Big|^q\,dw\,d\nu_2(a)\right)^{1/q}
\le C\left(\int_{\Hn}|v(z,t)\,\delta_rf(z,t)|^p\,dz\,dt\right)^{1/p},
\label{eq:pitt-dilated}
\end{align}
with the same constant $C$ as in the un-dilated statement, since $C$ is
independent of $f$.

\medskip
\noindent\textit{The left-hand side of \eqref{eq:pitt-dilated}:} By
Remark~\ref{rem:dilationcompatible},
\begin{align*}
u(a,w)\,\widetilde{\delta_rf}(a,w) = r^{-Q}\,u(a,w)\,\widetilde f\big(r^{-2}a,\,rw\big).
\end{align*}
Writing $a=r^2a'$, $w=r^{-1}w'$ and using $u(r^2a',r^{-1}w')=r^\beta u(a',w')$
(from $D_ru=r^\beta u$),
\begin{align*}
u(a,w) = u(r^2a',r^{-1}w') = r^\beta\,u\big(r^{-2}a,\,rw\big),
\end{align*}
so that
\begin{align*}
u(a,w)\,\widetilde{\delta_rf}(a,w) = r^{\beta-Q}\,\big[u\,\widetilde f\big]\big(r^{-2}a,\,rw\big).
\end{align*}
Changing variables $a\mapsto r^{-2}a$, $w\mapsto rw$ in the fan integral,
using $dw=r^{-2n}dw'$ and $d\nu_2(a)=r^{4n+2}\,d\nu_2(a')$ (since
$(\lambda,\tau)\mapsto(r^2\lambda,r^2\tau)$ preserves each ray $R_k$),
\begin{align*}
\int_\Omega\int_{\Cn}\Big|u(a,w)\,\widetilde{\delta_rf}(a,w)\Big|^q\,dw\,d\nu_2(a)
&= r^{(\beta-Q)q}\int_\Omega\int_{\Cn}\big|[u\widetilde f](a',w')\big|^q\,r^{-2n}\,dw'\;r^{4n+2}\,d\nu_2(a') \\
&= r^{(\beta-Q)q+2n+2}\int_\Omega\int_{\Cn}\big|u(a',w')\widetilde f(a',w')\big|^q\,dw'\,d\nu_2(a'),
\end{align*}
and since $Q=2n+2$,
\begin{align}
\left(\int_\Omega\int_{\Cn}\Big|u(a,w)\,\widetilde{\delta_rf}(a,w)\Big|^q\,dw\,d\nu_2(a)\right)^{1/q}
= r^{\beta-Q+Q/q}\,\big\|u\,\widetilde f\big\|_q.
\label{eq:lhs-dilated}
\end{align}

\medskip
\noindent\textit{The right-hand side of \eqref{eq:pitt-dilated}:} Using
$v(r^{-1}z',r^{-2}t')=r^{-\alpha}v(z',t')$ (from $\delta_rv=r^\alpha v$) and
the Jacobian $dz\,dt=r^{-Q}\,dz'\,dt'$ of $z'=rz$, $t'=r^2t$,
\begin{align*}
\int_{\Hn} |v(z,t)\,f(rz,r^2t)|^p\,dz\,dt
&= \int_{\Hn} |v(r^{-1}z',r^{-2}t')\,f(z',t')|^p\,r^{-Q}\,dz'\,dt' \\
&= r^{-\alpha p-Q}\int_{\Hn}|v(z',t')f(z',t')|^p\,dz'\,dt',
\end{align*}
so that
\begin{align}
\left(\int_{\Hn}|v(z,t)\,\delta_rf(z,t)|^p\,dz\,dt\right)^{1/p} = r^{-Q/p-\alpha}\,\|vf\|_p.
\label{eq:rhs-dilated}
\end{align}

\medskip
Substituting \eqref{eq:lhs-dilated} and
\eqref{eq:rhs-dilated} into \eqref{eq:pitt-dilated} gives
\begin{align*}
r^{\beta-Q+Q/q}\,\big\|u\,\widetilde f\big\|_q \le C\,r^{-Q/p-\alpha}\,\|vf\|_p.
\end{align*}
Since this holds for every $r>0$ with the same constant $C$ as the
un-dilated inequality $\|u\widetilde f\|_q\le C\|vf\|_p$, the two
$r$-exponents must agree,
\begin{align*}
\beta - Q + \frac{Q}{q} = -\alpha - \frac{Q}{p},
\end{align*}
which rearranges to the stated relation,
\begin{align*}
\frac1p+\frac1q = 1-\frac{\alpha+\beta}{Q}.
\end{align*}
\end{proof}

\subsection{Paley's inequality}

\begin{theorem}[Paley's inequality for $\FS$, {\cite[Thm.~6.3]{DGPT2026}}]
\label{thm:paley-sft}
Let $\phi$ be a positive function on $\Omega\times\Cn$ with
$\phi\in L^{1,\infty}(\Omega\times\Cn,dw\,d\nu_2)$. Then for $1<p\le2$ there
is a constant $C_p$ such that for all $f\in L^p(\Hn)$,
$$
\left(\int_\Omega\int_{\Cn}\big|\widetilde f(a,w)\big|^p\,\phi(a,w)^{2-p}\,dw\,d\nu_2(a)\right)^{1/p} \le C_p\,\|f\|_p.
$$
\end{theorem}

\begin{theorem}[Paley's inequality for the group Fourier transform]
\label{thm:paley-groupft}
Let $\phi$ be a positive function on $\Omega\times\Cn$ with
$\phi\in L^{1,\infty}(\Omega\times\Cn,dw\,d\nu_2)$. Then for $1<p\le2$ there
is a constant $C_p$ such that for every $f\in L^p(\Hn)$,
$$
\left(\int_\Omega\int_{\Cn}\Big|c_{n,k}\,\mathrm{tr}\big(\pi_{-\lambda}(w,0)^*\hat f(-\lambda)P_k(-\lambda)\big)\Big|^p\,\phi(a,w)^{2-p}\,dw\,d\nu_2(a)\right)^{1/p} \le C_p\,\|f\|_p.
$$
\end{theorem}

\begin{proof}
Substitute \Cref{eq:normalisedbridge} for $\widetilde f(a,w)$ in
\Cref{thm:paley-sft}.
\end{proof}

\begin{remark}
\label{rem:p2q2}
The $p=q=2$ Pitt-type inequalities of \cite[Thms.~7.2,~7.3,~7.6,~7.11]{DGPT2026}
connect Pitt's inequality to Hardy's inequality for the conformal
sublaplacian $\mathcal L^s$. These inequalities already possess
group Fourier transform companions, stated there directly in terms of
$\|\hat f(\lambda)P_k(\lambda)\|_{HS}^2$. This transport required the norm identity of \cite[\S4]{Thangavelu2023}, recorded here as
Proposition~\ref{prop:norm}, rather than the pointwise bridging identity
developed in this paper.
\end{remark}

\section{Bochner-Riesz Means on the Strichartz Fourier Transform}
\label{sec:bochnerriesz}

The Bochner-Riesz means for the Laplacian on $\mathbb R^d$, $(1-|\xi|^2/R^2)_+^\nu$
applied as a Fourier multiplier, are among the oldest objects in harmonic
analysis. The question of the smallest $\nu$ for which they are bounded on
$L^p(\mathbb R^d)$ for a given $p$ sits at the centre of the Fourier
restriction problem. This is because $\nu=0$ is the sharp spherical
multiplier, and it is bounded on $L^p$ only in a range governed by the
restriction theorem for the sphere. The Bochner-Riesz conjecture asks for
the sharp threshold $\nu(p)$ for every $1\le p\le\infty$. It remains open in
dimension $d\ge3$.

On $\Hn$, the analogous means are the operators $(1-R^{-2}\mathcal L)_+^\nu$,
$\nu\ge0$, $R>0$, built from the sublaplacian $\mathcal L$ in place of
$-\Delta$. Since the classical Stein-Tomas restriction theorem fails on
$\Hn$ for $p>1$ \cite{Muller1990}, the Fefferman-Stein route to
Bochner-Riesz available on $\mathbb R^d$ is unavailable here. Both the
classical, non-sharp threshold and the recent sharp, $p$-specific threshold
have therefore had to be proved by other means. The classical threshold
relies on pointwise kernel estimates, while the sharp threshold relies on a
wave-equation square-function estimate built from a parametrix for
$e^{it\sqrt{\mathcal L}}$.

A sharp Bochner-Riesz boundedness result for $\FS$ has recently been
obtained directly, by a fan-level argument, in \cite[Thm.~5.30]{LSWT}.
Here we show that the same classical and sharp thresholds for the
sublaplacian transport automatically to $\FS$ by the multiplier-transfer
mechanism of Section~\ref{sec:multiplier-transfer}, giving an
independent route to the same conclusion. The hard estimate for
Bochner-Riesz discussed here lives entirely on the operator-valued
side, and $\FS$ receives it by direct transport, via the Fourier bridge. We state the two
existing operator-valued theorems first, then the transport mechanism.
We apply this to get the two resulting SFT-side statements. As
Remark~\ref{rem:br-import} makes explicit, this transport is a
restatement rather than a reproof. Whether either threshold, in
particular the sharp one, can instead be reached by a proof carried out
natively on $\FS$ remains open, and we do not pursue it here.

For the remainder of this section, we set $D:=2n+1$, for the topological dimension of $\Hn$.

\subsection{The operator-valued theorems}
\label{subsec:br-gft}

\begin{theorem}[Classical Bochner-Riesz threshold for $\mathcal L$, \cite{Mauceri1981,Thangavelu1990Riesz}]
\label{thm:br-gft-classical}
Let $1\le p\le2$ (and, by duality, $2\le p\le\infty$), and
$\nu>D|1/p-1/2|$. Then $(1-R^{-2}\mathcal L)_+^\nu$ is bounded on $L^p(\Hn)$,
uniformly in $R>0$. 
\end{theorem}

\begin{theorem}[Sharp, $p$-specific Bochner-Riesz threshold for $\mathcal L$
(\cite{MNSS2026})]
\label{thm:br-gft-sharp}
Let $1\le p\le \frac{2(D+1)}{D+4}$ (and, by duality, the conjugate
range), and $\nu>D|1/p-1/2|-1/2$. Then $(1-R^{-2}\mathcal L)_+^\nu$ is bounded on
$L^p(\Hn)$, uniformly in $R>0$.
\end{theorem}

\subsection{The transport mechanism}
\label{subsec:br-transport}

Recall from Section~\ref{sec:multiplier-transfer} that a fan-multiplier
$m_g(\lambda,\tau):=g(\tau)$ depends on $a=(\lambda,(2k+n)|\lambda|)$ only
through $\tau=(2k+n)|\lambda|$. Such a multiplier defines the SFT-side
Fourier multiplier operator $T_{m_g}$ by
\begin{align*}
  \FS(T_{m_g}f)(a,w)=m_g(a)\,\FS(f)(a,w).
\end{align*}

\begin{proposition}[Transport for $\tau$-only multipliers]
\label{prop:taumultiplier}
For every bounded Borel $g:[0,\infty)\to\mathbb C$, $T_{m_g}=g(\mathcal L)$, as operators on $\mathcal S(\Hn)$.
\end{proposition}

\begin{proof}
By Theorem~\ref{thm:multiplier-transfer}, $\widehat{T_{m_g}f}(\mu)=\hat
f(\mu)\,m_g(H(-\mu))$. By definition,
\begin{align*}
  m_g(H(-\mu)) &= \sum_{k=0}^\infty m_g\big(-\mu,(2k+n)|\mu|\big)\,P_k(-\mu)\\
  &= \sum_{k=0}^\infty g\big((2k+n)|\mu|\big)\,P_k(-\mu)\\
  &= \sum_{k=0}^\infty g\big((2k+n)|\mu|\big)\,P_k(\mu)\\
  &= g(H(\mu)), 
\end{align*}
where we have used that $H(\mu)=H(-\mu)$ and consequently $P_k(\mu)=P_k(-\mu)$ for every $k$. Hence
\begin{equation}
  \widehat{T_{m_g}f}(\mu) = \hat f(\mu)\,g(H(\mu)).
  \label{eq:taumult1}
\end{equation}

On the other hand, the identity $(\mathcal Lf)\,\widehat{\ }\,(\mu) = \hat f(\mu)H(\mu)$ (\cite{Thangavelu1993}), combined with the standard correspondence between the joint spectral
calculus of $\mathcal L$ and the fibrewise functional calculus of $H(\mu)$, gives the following for any bounded Borel function $g:[0,\infty)\to\mathbb C$
\begin{equation}
(g(\mathcal L)f)\,\widehat{\ }\,(\mu) = \hat f(\mu)\,g(H(\mu))
\label{eq:taumult2}
\end{equation}
as in \cite{Folland1989,Thangavelu2004}. Comparing \Cref{eq:taumult1} and
\Cref{eq:taumult2}, $\widehat{T_{m_g}f}(\mu)=\widehat{g(\mathcal L)f}(\mu)$ for
a.e.\ $\mu$, and injectivity of the group Fourier transform on $L^1\cap L^2(\Hn)$
gives $T_{m_g}f=g(\mathcal L)f$ for every $f\in\mathcal S(\Hn)$.
\end{proof}

For $\nu\ge0$ and $R>0$ write $g_{\nu,R}(\tau):=(1-\tau/R^2)_+^\nu$, so that
$g_{\nu,R}(\mathcal L)=(1-R^{-2}\mathcal L)_+^\nu$.

\subsection{The transported SFT-side theorems}
\label{subsec:br-sft}

\begin{theorem}[Classical threshold, transported to $\FS$]
\label{thm:br-sft-classical}
Let $1\le p\le2$ (and, by duality, $2\le p\le\infty$), and let
$\nu>D|1/p-1/2|$. Then, for every $R>0$, $T_{m_{g_{\nu,R}}}=(1-R^{-2}\mathcal
L)_+^\nu$, and this operator extends to a bounded operator on $L^p(\Hn)$.
\end{theorem}

\begin{proof}
By Proposition~\ref{prop:taumultiplier} with $g=g_{\nu,R}$,
$T_{m_{g_{\nu,R}}}=(1-R^{-2}\mathcal L)_+^\nu$ as an identity of operators on
$\mathcal S(\Hn)$. Boundedness on $L^p(\Hn)$, uniformly in $R$, for $\nu$ and $p$
in the stated range, is same as in the conclusion of
Theorem~\ref{thm:br-gft-classical}. The two operators being identical, this
boundedness holds for $T_{m_{g_{\nu,R}}}$.
\end{proof}

\begin{theorem}[Sharp threshold, transported to $\FS$]
\label{thm:br-sft-sharp}
Let $1\le p\le \frac{2(D+1)}{D+4}$ (and, by duality, the conjugate
range), and let $\nu>D|1/p-1/2|-1/2$. Then, for every $R>0$,
$T_{m_{g_{\nu,R}}}=(1-R^{-2}\mathcal L)_+^\nu$, and this operator extends
to a bounded operator on $L^p(\Hn)$.
\end{theorem}

\begin{proof}
As in the proof of Theorem~\ref{thm:br-sft-classical}, Proposition
~\ref{prop:taumultiplier} gives $T_{m_{g_{\nu,R}}}=(1-R^{-2}\mathcal L)_+^\nu$. Boundedness on $L^p(\Hn)$, uniformly in $R$, for $\nu$ and $p$ in the
stated range, is the conclusion of Theorem~\ref{thm:br-gft-sharp}.
Identity of the two operators transfers this boundedness to $T_{m_{g_{\nu,R}}}$.
\end{proof}

\begin{remark}
\label{rem:br-import}
The proofs of Theorem~\ref{thm:br-sft-classical} and Theorem~\ref{thm:br-sft-sharp}
proceed by the single mechanism of Proposition~\ref{prop:taumultiplier},
translating Theorem~\ref{thm:br-gft-classical} or Theorem~\ref{thm:br-gft-sharp} into a statement for $\FS$. In particular, Theorem~\ref{thm:br-sft-sharp}
carries with it the full difficulty of \cite{MNSS2026}'s wave-equation
square-function argument. It remains open whether either threshold admits an
independent proof carried out natively on $\FS$. We examine the most natural
candidate route in Section~\ref{subsec:br-ceiling} below.
\end{remark}

\subsection{An interpolation ceiling}
\label{subsec:br-ceiling}

The two transported theorems of \Cref{subsec:br-transport} raise an obvious
question. Can either threshold be attained by an argument carried out natively on
$\FS$, without citing Theorem~\ref{thm:br-gft-classical} or
Theorem~\ref{thm:br-gft-sharp}? We examine the classical mechanism available
for this purpose. This reduces to the same estimate underlying
the cited proofs, as illustrated below.

\begin{remark}[The analytic-family route, and what it costs]
\label{rem:br-ceiling}
The standard way to prove a non-sharp Bochner-Riesz threshold without
restriction-type input is Stein's complex interpolation for an analytic family
of operators \cite{Stein1956}. For $z\in\mathbb C$ and $R>0$, set
$$
g_z(\tau):=(1-\tau/R^2)_+^z.
$$
This is an analytic family of Borel symbols. By \Cref{prop:taumultiplier},
$T_{m_{g_z}}=g_z(\mathcal L)$ for every $z$.

\textbf{For $\mathrm{Re}(z)=0$.} $|g_{i\beta,R}(\tau)|\le1$ for every $\tau\ge0$.
By the spectral theorem for the self-adjoint operator $\mathcal L$,
$$
\|g_{i\beta,R}(\mathcal L)\|_{L^2\to L^2}\le1.
$$
This bound uses neither $\FS$ nor the cited theorems.

\textbf{For $\mathrm{Re}(z)$ sufficiently large.} The argument requires the
convolution kernel of $g_z(\mathcal L)$,
$$
K_z(z,t) = (2\pi)^{-n-1}\int_{-\infty}^\infty \sum_{k=0}^\infty |\lambda|^n
g_z\big((2k+n)|\lambda|\big)\,\varphi^{n-1}_{k,\lambda}(z)\,e^{i\lambda t}\,d\lambda,
$$
same as in \Cref{eq:kernelformula}, to lie in
$L^1(\Hn)$.

Since $g_z(\tau)=0$ for $\tau\ge R^2$, the sum over $k$ is restricted to
$$
(2k+n)|\lambda| < R^2, \qquad\text{i.e.}\qquad k < \frac{R^2/|\lambda|-n}{2}.
$$
So, for fixed $\lambda$, only finitely many eigenvalues contribute. The
obstruction to absolute convergence is not summability in $k$. It is the
behaviour of the resulting finite sum as $\lambda\to0$, where the number of
surviving terms grows like $R^2/|\lambda|$. Controlling this requires at
least the bound
$$
\big\|\varphi^{n-1}_{k,\lambda}\big\|_{L^1(\Cn)}\sim C_n|\lambda|^{-n}k^{n-1}
$$
recorded in \Cref{rem:kgrowth}. This is the Laguerre-function growth rate
that any proof of this threshold, on either side of the bridge, must
control, since the kernel of $g_z(\mathcal L)$ is built from
$\varphi^{n-1}_{k,\lambda}$ regardless of whether the group Fourier
transform or the Strichartz Fourier transform is attached to the argument.

\textit{Conclusion.} As discussed above, the case $\mathrm{Re}(z)=0$ is
simple, and the case of $\mathrm{Re}(z)$ sufficiently large reduces to the Laguerre-function growth rate recorded in \Cref{rem:kgrowth}.
This growth rate is a property of $\varphi^{n-1}_{k,\lambda}$ alone, and is
controlled, by real-variable methods, in the proof of
\Cref{thm:br-gft-classical} given in \cite{Mauceri1981,Thangavelu1990Riesz}. These two cases show that any standalone route to an $\FS$-native version of \Cref{thm:br-sft-classical} built from this method would need to control this same growth rate independently, and so cannot improve on the classical threshold $\nu>D|1/p-1/2|$ of \Cref{thm:br-gft-classical}.
\end{remark}

\section{Concluding Remarks}
\label{sec:concluding}

The bridging identity of Theorem~\ref{thm:main} translates hypotheses on the
group Fourier transform into corresponding bounds on $\FS$. This recovers
Hardy's theorem, Ingham's theorem, and multiplier results, as illustrated in
Sections~\ref{sec:spectralidentity} and~\ref{sec:multiplier-transfer}.

The same identity also runs in the other direction. It transports weighted
norm inequalities for $\FS$ to the group Fourier transform, as discussed in
Section~\ref{sec:transport}, for the results of \cite{DGPT2026}.

\Cref{sec:bochnerriesz} transports the classical and sharp Bochner-Riesz
thresholds for the sublaplacian to $\FS$ by the same mechanism. This
recovers results obtained independently, by a direct fan-level argument, in
\cite{LSWT}.

\Cref{sec:weylbridge} records a companion identity at the level of the
classical and Strichartz Weyl transforms. Theorem~\ref{thm:main} is
recovered from it as a specialisation. We also explain why this Weyl bridge
does not carry the same reach as the Fourier bridge.

We have illustrated this mechanism on a few results, and we expect it to extend
further.

\end{document}